\documentclass[oneside,a4paper,11pt,notitlepage]{article}
\usepackage[left=0.8in, right=0.8in, top=1.5in, bottom=1.5in]{geometry}

\usepackage{authblk}
\usepackage[T1]{fontenc} % codifica dei font
\usepackage[utf8]{inputenc} % lettere accentate da tastiera
\usepackage[english]{babel}
\usepackage{lipsum} % genera testo fittizio
\usepackage{lmodern}
\usepackage{amssymb}
\usepackage{amsmath}
\usepackage{amsthm}
\usepackage{bm}
\usepackage{mathtools}
\usepackage{braket}
\usepackage{esint}
\newcommand{\abs}[1]{{\left|#1\right|}}

\usepackage{bigints}
\usepackage{enumitem}
\usepackage{booktabs}
\usepackage{graphicx}
\usepackage{tikz}
\usetikzlibrary{patterns}
\usepackage{multicol}
\usepackage{caption}
\usepackage{varwidth}
\usepackage{lipsum}% for context
\usepackage{appendix}
\usepackage{tabularx}
\usetikzlibrary{arrows.meta}
\numberwithin{equation}{section}
\usepackage[skins,theorems]{tcolorbox}
\tcbset{highlight math style={enhanced,
		colframe=black,colback=white,arc=0pt,boxrule=1pt}}
\theoremstyle{definition}

\theoremstyle{plain}
\newtheorem{teorema}{Theorem}[section]

\theoremstyle{definition}
\newtheorem{esempio}{Example}[section]
\newtheorem{oss}[esempio]{Remark}

\renewcommand{\div}{\text{div}}

\DeclareMathOperator{\R}{\mathbb{R}}

\DeclareMathOperator{\diam}{\, \textup{diam}}

\makeatletter

\newcommand{\myfootnote}[2]{\begingroup
	\def\@makefnmark{}%
	\addtocounter{footnote}{-1}%
	\footnote{\textbf{#1} #2}
	\endgroup}
\makeatother

\usepackage{hyperref}
\hypersetup{linktoc=none, bookmarksnumbered, colorlinks=true, linkcolor=magenta, citecolor=cyan}

\newcommand{\Addresses}{{% additional braces for segregating \footnotesize 
\bigskip 
  
   \medskip

    \textit{E-mail address}, F.~de Giovanni: \texttt{francesca.degiovanni@unina.it} 
  
   \medskip

 \textsc{Università degli studi di Napoli "Federico II", Dipartimento di Matematica e Applicazioni "R. Caccioppoli", Via Cintia, Complesso Universitario Monte S.
Angelo, 80126 Napoli, Italy.}
   
   \medskip 
     \textit{E-mail address}, F.~Salerno (corresponding author): \texttt{f.salerno@ssmeridionale.it} 
   \medskip 
   
 \textsc{Mathematical and Physical Sciences for Advanced Materials and Technologies, Scuola Superiore Meridionale, Via Mezzocannone 4, 80134 Napoli, Italy.}

 \par\nopagebreak 

}}

\title{The Rogers-Shephard inequality for nonlinear eigenvalues in some particular cases}
\author{Francesca de Giovanni, Francesco Salerno}
\date{}

\begin{document}
\maketitle
\begin{abstract}
    Let $\lambda_p(K)$ be the first Dirichlet eigenvalue of the $p$-Laplacian in the interior of a convex body $K\subset\R^n$. Denoting by $D(K)$ the difference body of $K$, we study the extremal problems associated to the quotient $\lambda_p(D(K))/\lambda_p(K)$. The maximum is $1$ and is attained, in particular, by every centrally symmetric convex body. After proving the existence of a minimizer in the case $n=2$, we prove that among regular polygons this minimum is attained by equilateral triangles for all $p\geq1$. In the special case $p=1$, we prove the minimality of the equilateral triangle among triangles.
\end{abstract}
\section{Introduction}
Let $K\subset\R^n$ be a convex body, namely, a compact convex set with nonempty interior. The \emph{difference body} $D(K)$ of $K$ is defined as
\begin{equation}\label{difference body}
    D(K)=K+(-K)=\{ k_1+k_2\,:\,k_1\in\, K,\,k_2\in\,(-K)\}.
\end{equation}
In the definition \eqref{difference body}, $-K$ is the reflection of $K$ about the origin, namely the set $-K=\{-k\,:\,k\,\in\,K\}$ and $+$ denotes the Minkowski sum of two convex bodies, that is
\begin{equation*}
    K_1+K_2=\{k_1+k_2\,:\, k_1\,\in\,K_1,\,k_2\,\in\,K_2 \}.
\end{equation*}
In 1920, W. Blaschke asked for bounds on the volume of the difference body $|D(K)|$ in terms of the volume of the original convex body $|K|$, that is, if $\mathcal{K}_n$ denotes the class of all convex bodies of $\R^n$ and $F(K)=|D(K)|/|K|$, he asked for
\begin{equation}\label{Prob Blaschke}
    \min_{K\in\mathcal{K}_n}F(K),\quad \max_{K\in\mathcal{K}_n}F(K).
\end{equation}
Before explaining the solutions to these problems proposed over the years, we want to stress that the existence of a minimizer (maximizer) in \eqref{Prob Blaschke} is guaranteed by the invariance of the functional $F$ under volume-preserving affine transformations. In more details, if $A\in GL(n)$ and $b\in\R^n$, we have $D(AK+b)=AD(K)$ and then $F(AK+b)=F(K)$. By John's Theorem, this invariance allows us to restrict the optimization problems in \eqref{Prob Blaschke} to convex bodies satisfying $B_1\subset K\subset nB_1$, where $B_1$ is the unit ball centered at the origin, and the existence of a minimizer (maximizer) follows from the Blaschke selection Theorem and the continuity of $F$ with respect to Hausdorff convergence (see \cite[\S 10.3]{Schneider_2013} for a more detailed discussion about the topic).\\
The minimization problem in \eqref{Prob Blaschke} is a consequence of the Brunn-Minkowski inequality, which states
\begin{equation}\label{BM ineq}
    |(1-t)K_0+tK_1|^\frac{1}{n}\geq (1-t)|K_0|^\frac{1}{n}+t|K_1|^\frac{1}{n},
\end{equation}
where $K_0,\,K_1\in\mathcal{K}_n,$ and $t\in[0,1]$. Then, using \eqref{BM ineq}
\begin{equation}\label{Max Vol}
    |D(K)|^\frac{1}{n}= \abs{\frac{1}{2}(2K)+\frac{1}{2}(-2K)}^\frac{1}{n}\geq\frac{1}{2}\abs{2K}^\frac{1}{n}+\frac{1}{2}\abs{-2K}^\frac{1}{n}=\abs{2K}^\frac{1}{n},
\end{equation}
that is
\begin{equation}\label{Max Vol 2}
    \frac{\abs{D(K)}}{\abs{K}}\geq 2^n.
\end{equation}
Moreover, since \eqref{BM ineq} holds as an equality if and only if $K_0$ and $K_1$ are homothetic, \eqref{Max Vol}, and so \eqref{Max Vol 2}, hold as equalities if and only if $K=-K$ up to translations, that is, $K$ is a centrally symmetric set. Then the minimization problem in \eqref{Prob Blaschke} is completely solved by centrally symmetric sets. The maximization problem is actually more involved. It was solved in full generality in 1957 by C. A. Rogers and G. C. Shephard (see \cite{RogersShephard} for the proof and for all the details about previous contributions), proving that
\begin{equation}\label{Rogers Shephard}
    \frac{\abs{D(K)}}{\abs{K}}\leq\binom{2n}{n},
\end{equation}
with equality if and only if $K$ is a simplex.\\
From now on, we will consider a normalization in the definition of the difference body, that is
\begin{equation*}
    D(K)=\frac{K+(-K)}{2}.
\end{equation*}
We notice that, with this normalization, the lower and upper bounds become
\begin{equation*}
   1 \leq \frac{\abs{D(K)}}{\abs{K}}\leq \frac{1}{2^n}\binom{2n}{n}.
\end{equation*}
This normalization will be useful in the computation below. We remark that, in our new notation, $D(K)$ is also known in the literature as the \emph{central symmetrization} of $K$. We mention that $D(K)$ has the same mean width and diameter as $K$ and then, in dimension $n=2$, it has the same perimeter as $K$ (see \cite[Chapter 1.4, \S 3.3]{HCG} for other properties of this symmetrization).\\
In this work we want to study a problem similar to \eqref{Prob Blaschke}, replacing the volume with the first eigenvalue of the $p$-Laplace operator, that is the least real number $\lambda_p(\Omega)$ such that
\begin{equation*}
    \begin{cases}
        -\Delta_p u=\lambda_p(\Omega)|u|^{p-2}u & \text{ in }\Omega\\
        u=0 & \text{ on } \partial\Omega
    \end{cases}
\end{equation*}
admits a nontrivial weak solution, where $\Delta_pu=\div(\abs{\nabla u}^{p-2}\nabla u)$ and $\Omega$ is an open, bounded, convex set of $\R^n$. We observe that for $p=1$, $\lambda_p(\Omega)=h(\Omega)$ is the \emph{Cheeger constant} of $\Omega$ (see Section \ref{SecCheeger} for the definition).\\
Throughout the paper, when $K$ is a convex body, the constant $\lambda_p(K)$ denotes the first eigenvalue of its interior.\\
In the same spirit of \eqref{Max Vol 2}, a maximization result for the quotient
\begin{equation*}
    \frac{\lambda_p(D(K))}{\lambda_p(K)}
\end{equation*}
is immediate. Indeed the Brunn-Minkowski inequality for $\lambda_p$ holds
\begin{equation}\label{Brascamp-Lieb}
    \lambda_p((1-t)K_0+tK_1)^{-\frac{1}{p}}\geq(1-t)\lambda_p(K_0)^{-\frac{1}{p}}+t\lambda_p(K_1)^{-\frac{1}{p}}.
\end{equation}
The previous result goes back to Brascamp and Lieb for the case $p=2$ (see \cite{BrascampLieb}). The generalization to $p>1$ was achieved in \cite{ColesantiCuoghiSalani} and the case $p=1$ was treated in \cite{Ilias}. 
It was proved in \cite{Colesanti} that, for $p=2$, if $K_0$ and $K_1$ have $C^2$ boundaries, equality holds in \eqref{Brascamp-Lieb} if and only if $K_0$ and $K_1$ are homothetic. For $p>1$, the same conclusion holds for $C^2$ convex bodies if $n=2$ or $K_0$ and $K_1$ have positive Gauss curvature at each point of their boundary and this was proved in \cite{ColesantiCuoghiSalani}. Even if the equality case of \eqref{Brascamp-Lieb} for $p=1$ has not been characterized, it is clear that any necessary and sufficient condition should be formulated in terms of the Cheeger sets $\mathcal{C}_{K_0}$, $\mathcal{C}_{K_1}$ rather than on $K_0$, $K_1$ (see Section \ref{SecCheeger} for the definition of the Cheeger set).
As in \eqref{Max Vol}, with $K_0=K$, $K_1=-K$ and $t=1/2$ in \eqref{Brascamp-Lieb}, we find following sharp upper bound 
    \begin{equation}\label{Massimo rapporto}
        \frac{\lambda_p(D(K))}{\lambda_p(K)}\leq 1,\quad \forall p\geq1.
    \end{equation}
\begin{oss}
    We observe that whenever $K$ is centrally symmetric, \eqref{Massimo rapporto} holds with equality sign. The equality in \eqref{Massimo rapporto}, as a consequence of the equality case in \eqref{Brascamp-Lieb}, can be characterized in the following cases. If $p=2$, $K$ is of class $C^2$ and \eqref{Massimo rapporto} holds with equality sign, then $K$ is centrally symmetric. If $p>1$,  $K$ is of class $C^2$ and one of the following two assumptions holds:
    \begin{itemize}
        \item[(\textit{i})] the dimension is $n=2$,
        \item[(\textit{ii})] $K$ has positive Gauss curvature at each point of its boundary,
    \end{itemize}
    then equality in \eqref{Massimo rapporto} implies that $K$ is centrally symmetric.
\end{oss}
For the minimization problem we restrict our analysis to the planar case. A first step in this direction is the existence of a minimizer.
\begin{teorema}\label{Teo Min}
    For all $p\geq1$, there exists a convex body $K^*\subset\R^2$ such that
    \begin{equation*}
        \min_{K\in\mathcal{K}^2}  \frac{\lambda_p(D(K))}{\lambda_p(K)}= \frac{\lambda_p(D(K^*))}{\lambda_p(K^*)}>0.
    \end{equation*}
\end{teorema}
A step forward in the minimization problem can be made if we restrict our attention to the class of regular polygons, as stated in the following result.
\begin{teorema}\label{Teo Pol Reg}
    Let $P_N$ be a regular $N$-gon, with $N\geq 3$ odd. Then
    \begin{equation*}
        \frac{\lambda_p(D(P_N))}{\lambda_p(P_N)}\geq\frac{\lambda_p(D(P_3))}{\lambda_p(P_3)},
    \end{equation*}
    with equality if and only if $N=3$. If $N\geq 3$ is even, then
    \begin{equation}\label{N pari}
        \frac{\lambda_p(D(P_N))}{\lambda_p(P_N)}=1.
    \end{equation}
\end{teorema}
We note that Theorem \ref{Teo Pol Reg} can be obtained in the cases $p\in\{1,2\}$, as a consequence of the following stronger result.
\begin{teorema}\label{teo monotonia}
    Let $p\in\{1,2\}$ and let $P_N$ be a regular $N$-gon, with $N\geq 3$ odd. Then 
    \begin{equation*}
        \frac{\lambda_p(D(P_N))}{\lambda_p(P_N)}\leq\frac{\lambda_p(D(P_{N+2}))}{\lambda_p(P_{N+2})}.
    \end{equation*}
    If $N\geq 3$ is even, then
    \begin{equation}\label{N pari}
        \frac{\lambda_p(D(P_N))}{\lambda_p(P_N)}=1.
    \end{equation}
\end{teorema}
We want to stress that in the Rogers-Shephard inequality \eqref{Rogers Shephard}, all the simplices have the same value from the invariance of their functional under volume-preserving affine transformations. When the volume is replaced by $\lambda_p$, such a property does not hold anymore (see Remark \ref{Triangoli assottigliati}). Then, at least in the limiting case $p=1$, where $\lambda_1(\Omega)=h(\Omega)$ is the so-called Cheeger constant of the set $\Omega$, we can prove the minimization result among triangles. 
\begin{teorema}\label{Cheeger tra triangoli}
    Let $T\subset\R^2$ be a triangle. Then
    \begin{equation*}
        \frac{h(D(T))}{h(T)}\geq\frac{h(D(T_{eq}))}{h(T_{eq})},
    \end{equation*}
    where $T_{eq}$ is any equilateral triangle.
\end{teorema}
\begin{oss}
    A direct consequence of Theorems \ref{Teo Pol Reg}-\ref{Cheeger tra triangoli} is the following. Let $P\in\{P_N\,:\,N\geq 3 \text{ odd}\}\cup\{T\,:\, T\text{ is a triangle}\}$ and let $K$ be a convex set such that $\mathcal{C}_P\subset K\subset P$. Then $h(K)=h(P)$ and $D(K)\subset D(P)$. This implies, from the previous results, that
    \begin{equation*}
        \frac{h(D(K))}{h(K)}\geq\frac{h(D(P))}{h(P)}\geq \frac{h(D(T_{eq}))}{h(T_{eq})}.
    \end{equation*}
\end{oss}
We observe that in the case $p\rightarrow+\infty$, the minimization and maximization problems for the quotient that appears in \eqref{Massimo rapporto} are completely solved (see Section \ref{p infinito}).
We remark that in the special case in which $K\subset\R^2$ is a body of constant width $c$, then $D(K)$ is a ball with radius $c/2$. Thus, the minimization of the quotient in Theorem \ref{Teo Min} reduces to the problem
\begin{equation*}
    \max\{\lambda_p(K)\,:\, K \text{ is a body of constant width }c \}.
\end{equation*}
An answer to this problem was given by Henrot and Lucardesi, who proved that the maximum is achieved by the Reuleaux triangle in the case $n=2$ and $p=1$. In the same paper the authors conjecture the validity of the same result for general $p$ (see \cite{HenrotLucardesi} and \cite{Bogosel1} for a different proof). In a recent paper, an affirmative answer to this conjecture is given for $p=2$ (see \cite{Bogosel2}). In the case $n=2$, so when the equality case in \eqref{Massimo rapporto} is characterized, we can improve the inequality in a quantitative way under the additional assumption that the set $K$ has constant width.
\begin{teorema}\label{Stabilità}
    Let $K\subset\R^2$ be a convex body with constant width $w$. Let $p>1$. Then
    \begin{equation*}
        1-\frac{\lambda_p(D(K))}{\lambda_p(K)}\geq \min\left\{1,\frac{p}{2}\right\}\frac{16}{\pi w^2}\inf_{z\in\R^2}d_\mathcal{H}(K,z+D(K))^2.
    \end{equation*}
\end{teorema}

\medskip
The paper is organized as follows. In Section \ref{SecPrel}, we introduce
the geometric tools and recall the properties of $\lambda_p$ and $h$
needed in the sequel. In particular, Subsection \ref{p infinito} is
devoted to the limiting case $p\to+\infty$. Section \ref{SecProof}
contains the proofs of Theorems \ref{Teo Min}-\ref{Teo Pol Reg}-\ref{Cheeger tra triangoli}-\ref{Stabilità}, while the proof of Theorem \ref{teo monotonia} is given in Appendix \ref{Appendix}.

\section{Preliminaries}\label{SecPrel}
We start this section with some preliminaries on the geometric tools that we will need later (see \cite{Schneider_2013} for more details).\\
Let $K\subset\R^n$ be a closed convex set with $\emptyset\not=K\not=\R^n$. The \emph{support function} of $K$ is defined by
\begin{equation*}
    h(K,\xi)=\sup\{\langle x,\xi \rangle\,:\, x\in K \} \quad\text{for }\xi\in\R^n.
\end{equation*}
The \emph{width function} of $K$ can be defined from the support function as follows
\begin{equation*}
    w(K,\xi)=h(K,\xi)+h(K,-\xi)\quad\text{for }\xi\in\mathbb{S}^{n-1}.
\end{equation*}
The number $w(K,\xi)$ is the width of $K$ in the direction $\xi$, that is, the distance between the two supporting planes of $K$ orthogonal to $\xi$. The maximum of the width function,
\begin{equation*}
    \mathrm{diam}(K)=\max\{w(K,\xi):\xi\in\mathbb{S}^{n-1}\}
\end{equation*}
is called the \emph{diameter} of $K$. We will denote the minimum value of the width function with $w(K)$. 
A body of constant width will be a convex body $K$ such that $\mathrm{diam}(K)=w(K)$.
Let $K_1,\,K_2$ be two convex sets in $\mathbb{R}^n$. The \emph{Hausdorff distance} between $K_1$ and $K_2$ is defined as
\begin{equation*}
    d_{\mathcal{H}}(K_1,K_2) := \inf\left\{ \varepsilon>0 \, : \,  K_1 \subset K_2 + \varepsilon B_1 , \, K_2 \subset K_1 + \varepsilon B_1  \right\}.
\end{equation*}
The next result was proved by Groemer (see \cite[Corollary 1]{Groemer}). We will state it in the form that will be useful later in the proof of Theorem \ref{Stabilità}.
\begin{teorema}\label{Groemer}
    If $K\subset\R^2$ is a convex body of constant width $w$, then
    \begin{equation*}
        1-\frac{\abs{K}}{\abs{D(K)}}\geq \frac{16}{\pi w^2}\inf_{z\in\R^2}d_\mathcal{H}(K,z+D(K))^2.
    \end{equation*}
\end{teorema}
\subsection{The first Dirichlet $p$-Laplacian eigenvalue}\label{subLambdap}
Let $\Omega\subset \mathbb{R}^n$ be a set of finite measure. The first eigenvalue of the $p$-Laplacian on $\Omega$ admits the following variational characterization:
\begin{equation}
    \label{rel}
    \lambda_{p}(\Omega)=\min_{\substack{w\in W_0^{1,p}(\Omega) \\ w \neq 0}} \frac{\displaystyle{\int_\Omega \abs{\nabla w}^p\, dx}}{\displaystyle{\int_\Omega \abs{w}^p\, dx}}.
\end{equation}
The minimum is attained, and any minimizer $u$ provides a weak solution to the corresponding $p$-Laplace eigenvalue problem with homogeneous Dirichlet boundary conditions, namely
\begin{equation}
\label{autoval_problem}
\begin{cases}
-\Delta_p u=\lambda_{p}(\Omega) \abs{u}^{p-2} u & \text{ in } \Omega, \\
u=0 & \text{ on } \partial \Omega.
\end{cases}
\end{equation}
The first eigenvalue $\lambda_p(\Omega)$ is positive and simple. Moreover, when $\Omega$ is connected, its associated eigenfunction can be chosen to be strictly positive in $\Omega$, and every eigenfunction corresponding to $\lambda_p(\Omega)$ has a constant sign (see, for instance, \cite{Lind} for a detailed account).

Another important property is the monotonicity of the first eigenvalue with respect to domain inclusion, which follows directly from the variational characterization \eqref{rel}. Indeed, if $\Omega_1\subseteq\Omega_2$ are two bounded domains, then
\begin{equation}\label{monotonia}
\lambda_p(\Omega_2)
\leq \lambda_p(\Omega_1).
\end{equation}

Furthermore, the first eigenvalue satisfies a natural scaling property. More precisely, for every $t>0$, setting $t\Omega=\{tx:x\in\Omega\}$, one has
\begin{equation*}
\lambda_p(t\Omega)
=t^{-p}\lambda_p(\Omega).
\end{equation*}
Moreover, $\lambda_p(\Omega)$ is invariant under translations and orthogonal transformations of the domain.

Among the geometric properties of the first eigenvalue, the Faber--Krahn inequality plays a particularly important role. This fundamental result in shape optimization and spectral geometry is of independent mathematical interest and is also instrumental in the proofs presented in this work. It states that
\begin{equation}\label{fkp}
    |\Omega|^{\frac{p}{n}}\lambda_p(\Omega)\geq |B|^{\frac{p}{n}}\lambda_p(B),
\end{equation}
where $B$ is any ball. Moreover equality holds in \eqref{fkp} if and only if $\Omega$ is a ball. The classical inequality was first established for the case $p=2$ by Faber \cite{Faber} and Krahn \cite{Krahn}, and was subsequently extended to the range $1<p<+\infty$ for the first eigenvalue of the Dirichlet $p$-Laplacian (see, for instance, \cite{Bhatta} and \cite{Fuscomaggipratelli}).

In the literature, numerous further estimates for the eigenvalues of the $p$-Laplacian have been established under various constraints and boundary conditions. We recall now some additional results that are relevant to our purposes.

In \cite{BrascoLower,BrascoUpper} Brasco establishes the following upper and lower bounds for the Dirichlet eigenvalue of the $p$-Laplacian
\begin{equation*}
    \lambda_p(\Omega)\geq\Bigl(\frac{\pi_p}{2}\Bigr)^p \frac{1}{(r({\Omega}))^p},
\end{equation*}

\begin{equation*}
    \lambda_p(\Omega)\leq\Bigl(\frac{\pi_p}{2}\Bigr)^p \Biggl(\frac{P(\Omega)}{|\Omega|}\Biggr)^p,
\end{equation*}
where $r(\Omega)$ is the inradius of $\Omega$, i.e. the radius of the largest ball contained in $\Omega$, and $P(\Omega)$ denotes its distributional perimeter and $\pi_p^p=\lambda_p(S)$ is the first eigenvalue of the segment $S=(0,1)$.

For our purposes, we shall apply the above inequalities to the case in which $\Omega$ is a rectangle $R_{l,w}$ with side lengths $l$ and $w$, obtaining
\begin{equation}\label{BrascoLower}
    \lambda_p(R_{l,w})\geq\frac{\lambda_p(S)}{2^p(r({R_{l,w}}))^p},
\end{equation}
\begin{equation}\label{BrascoUpper}
    \lambda_p(R_{l,w})\leq\left(\frac{1}{l}+\frac{1}{w}\right)^p\lambda_p(S).
\end{equation}

\subsection{The case $p\rightarrow 1$: the Cheeger constant}\label{SecCheeger}
Let $\Omega \subset \mathbb{R}^n$, with $n \geq 2$, be a bounded
domain. The Cheeger problem consists in determining the quantity
\begin{equation}\label{eq:cheeger-constant}
    h(\Omega) := \inf \left\{
        \frac{P(E)}{|E|}:
        E \subseteq \Omega,\ E \text{ measurable},\ |E|>0
    \right\}.
\end{equation}
The quantity $h(\Omega)$ is called the \emph{Cheeger constant} of $\Omega$, and any set $\mathcal{C}_\Omega \subseteq \Omega$ attaining the infimum in \eqref{eq:cheeger-constant} is called a \emph{Cheeger set} of $\Omega$.
Since the pioneering work of Cheeger \cite{Cheeger}, this problem has attracted considerable attention. An introduction to its main properties and applications can be found in \cite{Parini}. We recall that every bounded domain with Lipschitz boundary admits at least one
Cheeger set, although uniqueness may fail without further geometric assumptions. If $\Omega$ is convex, its Cheeger set is unique, up to sets of measure zero, and is itself convex \cite{AlterCaselles}. In the planar convex case, an explicit characterization of the Cheeger set was proved by  Kawohl and Lachand-Robert. In more details, if $\Omega\subset\R^2$ is convex set and $0<t<r(\Omega)$, we define the inner parallel set (or erosion) of $\Omega$ as
\begin{equation*}
    \Omega_t=\{x\in\Omega\,:\,\mathrm{dist}(x,\partial\Omega)>t\},
\end{equation*}
and we have the following result.
\begin{teorema}[\cite{KawohlL-R}]\label{Kawhol-Lachand-Robert}
     Let $\Omega\subset\R^2$ be a convex set.  There exists a unique value $t = t^*(\Omega) > 0$ such that $|\Omega_t|=\pi t^2$. Then $h(\Omega)=1/t$ and the Cheeger set of $\Omega$ is $\mathcal{C}_\Omega=\Omega_{t}+tB_1$, with $B_1$ denoting the unit disk.
\end{teorema}
We recall also that the Cheeger constant is continuous under Hausdorff convergence (see, for instance, \cite{Ilias}).
A different interpretation of the Cheeger constant $h(\Omega)$ was given in \cite{KawohlFridman}, in which the authors prove that $\lambda_p(\Omega)\rightarrow h(\Omega)$ as $p\rightarrow 1^+$ (see also \cite{KawohlNovaga, KawohlSchurict}). We mention that the analogue of \eqref{fkp} for $h$ is the following Faber-Krahn inequality for the Cheeger constant:
\begin{equation*}
    \abs{\Omega}^\frac{1}{n}h(\Omega)\geq \abs{B}^\frac{1}{n}h(B),
\end{equation*}
for any Borel set $\Omega\subset\R^n$, where $B$ is any ball. In the planar case, a strengthened version of the Faber-Krahn inequality for the Cheeger constant is its polygonal version, that is, the regular $N$-gon minimizes the Cheeger constant among polygons with a given area and $N$ sides (see \cite{BucurFragalaPolya} for the proof and \cite{CarocciaNeumayer} for the stability version of this result). We finally mention that a reverse isoperimetric inequality and a Mahler-type inequality in the plane are proved in \cite{BucurFragalaReverse} (see also \cite{FMP} for other sharp inequalities for the Cheeger constant of planar convex sets).

\subsection{The case $p\rightarrow+\infty$: the inradius}\label{p infinito}
The limiting case as $p\rightarrow +\infty$ has attracted considerable attention in the literature, with numerous works addressing the behaviour of the eigenvalues of the $p$-Laplacian under different types of boundary conditions.

The pioneering contributions \cite{Lin_ju_lambda2,JLM} focus on the Dirichlet eigenvalue problem, establishing the convergence of the eigenvalues as $p\rightarrow\infty$ and providing a complete characterization of the limiting problems in terms of suitable geometric quantities. In particular, it holds that

\begin{equation*}
    \lim_{p\rightarrow+\infty}(\lambda_p(\Omega))^\frac{1}{p}=\frac{1}{r(\Omega)}.
\end{equation*}
We observe that, if $K\subset\R^n$ is a convex body, then
\begin{equation}\label{InraggioDifference}
    r(D(K))=\frac{w(K)}{2}.
\end{equation}
Then the quotient in \eqref{Massimo rapporto}, with the appropriate normalization, for $p\rightarrow+\infty$, is
\begin{equation*}
    \lim_{p\rightarrow+\infty}\frac{\lambda_p(D(K))^\frac{1}{p}}{\lambda_p(K)^\frac{1}{p}}=\frac{2r(K)}{w(K)}.
\end{equation*}
Then an upper bound for our quotient follows directly from \eqref{InraggioDifference}, that gives
\begin{equation}\label{UpperInfinito}
    \frac{2r(K)}{w(K)}\leq1.
\end{equation}
The equality case in \eqref{UpperInfinito} was characterized in the planar case in \cite{CifrePedro}. In more details, when $n=2$, the authors prove that equality holds in \eqref{UpperInfinito} if and only if a ball of maximal area contained in $K$ has two antipodal contact points with $\partial K$ (then, for instance, any ball or centrally symmetric convex body attains the equality). To the best of our knowledge the previous characterization was known only in the planar case. We sketch for completeness the proof for general $n\geq2$, since it is very direct. \\
Assume that a ball with maximal volume contained in $K$ is centered at the origin. Then
\begin{equation*}
    h(K,\xi)\geq r(K)\quad \text{for all }\xi\in\mathbb{S}^{n-1}.
\end{equation*}
Moreover, from \eqref{InraggioDifference}, we have
\begin{equation*}
    r(D(K))=\frac{1}{2}\min_{\xi\in\mathbb{S}^{n-1}}(h(K,\xi)+h(K,-\xi)).
\end{equation*}
Then $r(D(K))=r(K)$ if and only if there exists a direction $\xi\in\mathbb{S}^{n-1}$ such that $h_K(\xi)=h_K(-\xi)=r(K)$, that is, if and only if $K$ has two supporting hyperplanes that are tangent to this ball at the points $\pm \xi r(K)$.\\
Regarding the minimization problem, as a consequence of \cite[Corollary 4.1 - Theorem 5.1]{BetkeHenk} we get
\begin{equation*}
    \frac{r(K)}{r(D(K))}=\frac{2r(K)}{w(K)}\geq c_n^{-1},
\end{equation*}
where
\begin{equation*}
    c_n=\begin{cases}
        \sqrt{n} & \text{ if $n$ is odd},\\
        \frac{n+1}{\sqrt{n+2}} & \text{ if $n$ is even.}
    \end{cases}
\end{equation*}
Moreover equality holds if and only if there exists a regular simplex $T$ such that $K\subset T$, $r(K)=r(T)$, $w(K)=w(T)$. When $n=2$, these conditions imply that $K=T$. For $n\geq3$ this is not true in general, as pointed out in \cite[(6.21)]{DGK63}.

\section{Proof of the results}\label{SecProof}
\begin{proof}[Proof of Theorem \ref{Teo Min}]
    Without loss of generality we can assume that $o\in \mathrm{int} (K)$
    We consider first the case $p>1$. Recall that, by John's Theorem, there exists a unique ellipse $E$ such that $E\subset K\subset 2E$ and then, since $D(E)=E$, also $E\subset D(K)\subset 2E$. This implies that
    \begin{equation*}
        \frac{\lambda_p(D(K))}{\lambda_p(K)}\geq 2^{-p}\frac{\lambda_p(E)}{\lambda_p(E)}=2^{-p}.
    \end{equation*}
    Then the infimum of the quotient is positive. From the invariance under translation and homothety of the quotient, we can assume that a minimizing sequence $\{K_j\}_j\subset\mathcal{K}^2$ satisfies
    \begin{equation*}
        \diam(K_j)=1,\quad 0\in \mathrm{int}(K_j).
    \end{equation*}
    Then by the Blaschke selection Theorem we have that, up to a subsequence, $K_j\rightarrow K^*$ in the Hausdorff metric, where $K^*$ is a convex set. To conclude the proof, we have to show that $K^*$ has nonempty interior. 
    We first observe that if
    \begin{equation*}
        \inf_{K\in\mathcal{K}^2}\frac{\lambda_p(D(K))}{\lambda_p(K)}=1,
    \end{equation*}
    then \eqref{Massimo rapporto} implies that the quotient is identically equal to $1$, so every convex body is a minimizer. We may therefore assume that
    \begin{equation}\label{inf minore di 1}
        \inf_{K\in\mathcal{K}^2}\frac{\lambda_p(D(K))}{\lambda_p(K)}<1.
    \end{equation}
    If $K^*$ has empty interior, then it must be a segment. Then in the remaining part of the proof we will prove that, in this case, we have
    \begin{equation*}
        \frac{\lambda_p(D(K_j))}{\lambda_p(K_j)}\rightarrow1,
    \end{equation*}
    which contradicts \eqref{inf minore di 1}.\\
    \begin{figure}
        \centering
        \scalebox{0.9}{

\tikzset{every picture/.style={line width=0.75pt}} %set default line width to 0.75pt        

\begin{tikzpicture}[x=0.75pt,y=0.75pt,yscale=-1,xscale=1]

%Shape: Polygon Curved [id:ds6079488361762495] 
\draw   (275.4,149.17) .. controls (261.86,177.64) and (240.64,211.35) .. (163.76,199.97) .. controls (86.88,188.6) and (67.5,176.35) .. (25.75,150.42) .. controls (-15.99,124.5) and (199.78,48.82) .. (241.53,74.74) .. controls (283.27,100.66) and (288.93,120.7) .. (275.4,149.17) -- cycle ;
%Straight Lines [id:da2906742967864536] 
\draw    (20,219.23) -- (20.57,30.04) ;
\draw [shift={(20.58,28.04)}, rotate = 90.17] [color={rgb, 255:red, 0; green, 0; blue, 0 }  ][line width=0.75]    (10.93,-3.29) .. controls (6.95,-1.4) and (3.31,-0.3) .. (0,0) .. controls (3.31,0.3) and (6.95,1.4) .. (10.93,3.29)   ;
%Straight Lines [id:da3574947328683137] 
\draw    (-0.7,140.35) -- (322.59,140.7) ;
\draw [shift={(324.59,140.7)}, rotate = 180.06] [color={rgb, 255:red, 0; green, 0; blue, 0 }  ][line width=0.75]    (10.93,-3.29) .. controls (6.95,-1.4) and (3.31,-0.3) .. (0,0) .. controls (3.31,0.3) and (6.95,1.4) .. (10.93,3.29)   ;
%Straight Lines [id:da08497639838824766] 
\draw [color={rgb, 255:red, 245; green, 166; blue, 35 }  ,draw opacity=1 ]   (20.95,139.91) -- (278.39,140.42) ;
%Straight Lines [id:da6341330971094198] 
\draw [color={rgb, 255:red, 74; green, 144; blue, 226 }  ,draw opacity=1 ]   (201.32,70.14) -- (201.9,201.44) ;
%Shape: Rectangle [id:dp007671217555461962] 
\draw  [color={rgb, 255:red, 65; green, 117; blue, 5 }  ,draw opacity=1 ] (54.73,113.49) -- (264.85,113.49) -- (264.85,166.97) -- (54.73,166.97) -- cycle ;
%Straight Lines [id:da158334872782266] 
\draw    (332.66,140.35) -- (655.95,140.7) ;
\draw [shift={(657.95,140.7)}, rotate = 180.06] [color={rgb, 255:red, 0; green, 0; blue, 0 }  ][line width=0.75]    (10.93,-3.29) .. controls (6.95,-1.4) and (3.31,-0.3) .. (0,0) .. controls (3.31,0.3) and (6.95,1.4) .. (10.93,3.29)   ;
%Straight Lines [id:da10917960208165667] 
\draw    (490.29,219.23) -- (490.86,30.04) ;
\draw [shift={(490.87,28.04)}, rotate = 90.17] [color={rgb, 255:red, 0; green, 0; blue, 0 }  ][line width=0.75]    (10.93,-3.29) .. controls (6.95,-1.4) and (3.31,-0.3) .. (0,0) .. controls (3.31,0.3) and (6.95,1.4) .. (10.93,3.29)   ;
%Shape: Polygon Curved [id:ds006128269497607364] 
\draw   (612.54,156.14) .. controls (597.06,189.33) and (481.85,218.33) .. (433.21,202.74) .. controls (384.58,187.16) and (351.05,158.83) .. (364.27,123.89) .. controls (377.49,88.95) and (541.6,58.73) .. (578.66,81.71) .. controls (615.73,104.7) and (628.01,122.95) .. (612.54,156.14) -- cycle ;
%Straight Lines [id:da2739861738573274] 
\draw [color={rgb, 255:red, 74; green, 144; blue, 226 }  ,draw opacity=1 ]   (490.61,75.26) -- (490.61,205.58) ;
%Straight Lines [id:da36974251849743767] 
\draw [color={rgb, 255:red, 245; green, 166; blue, 35 }  ,draw opacity=1 ]   (361.86,140.14) -- (619.3,140.65) ;
%Shape: Rectangle [id:dp6176435376537233] 
\draw  [color={rgb, 255:red, 65; green, 117; blue, 5 }  ,draw opacity=1 ] (357.36,84.84) -- (614.33,66.02) -- (623.85,195.99) -- (366.89,214.82) -- cycle ;

% Text Node
\draw (83.27,146.28) node [anchor=north west][inner sep=0.75pt]  [font=\tiny,color={rgb, 255:red, 245; green, 166; blue, 35 }  ,opacity=1 ]  {$\mathrm{diam}( K_{j})$};
% Text Node
\draw (203.82,97.65) node [anchor=north west][inner sep=0.75pt]  [font=\tiny,color={rgb, 255:red, 74; green, 144; blue, 226 }  ,opacity=1 ]  {$h_{j}$};
% Text Node
\draw (75.95,67.7) node [anchor=north west][inner sep=0.75pt]    {$K_{j}$};
% Text Node
\draw (110.98,174.08) node [anchor=north west][inner sep=0.75pt]  [font=\scriptsize,color={rgb, 255:red, 65; green, 117; blue, 5 }  ,opacity=1 ]  {$R_{tL_{j} ,\ ( 1-t) h_{j}}$};
% Text Node
\draw (494.68,97.65) node [anchor=north west][inner sep=0.75pt]  [font=\tiny,color={rgb, 255:red, 74; green, 144; blue, 226 }  ,opacity=1 ]  {$h_{j}$};
% Text Node
\draw (440.68,147.22) node [anchor=north west][inner sep=0.75pt]  [font=\tiny,color={rgb, 255:red, 245; green, 166; blue, 35 }  ,opacity=1 ]  {$\mathrm{diam}( K_{j})$};
% Text Node
\draw (402.98,102.06) node [anchor=north west][inner sep=0.75pt]    {$D( K_{j})$};
% Text Node
\draw (360.48,63.01) node [anchor=north west][inner sep=0.75pt]  [font=\scriptsize,color={rgb, 255:red, 65; green, 117; blue, 5 }  ,opacity=1 ]  {$R_{\mathrm{diam}( K_{j}) ,\ h_{j}}{}$};

\end{tikzpicture}}
        \caption{The construction of the rectangle contained in $K_j$ and the rectangle containing $D(K_j)$.}
        \label{esistenza minimo}
    \end{figure}
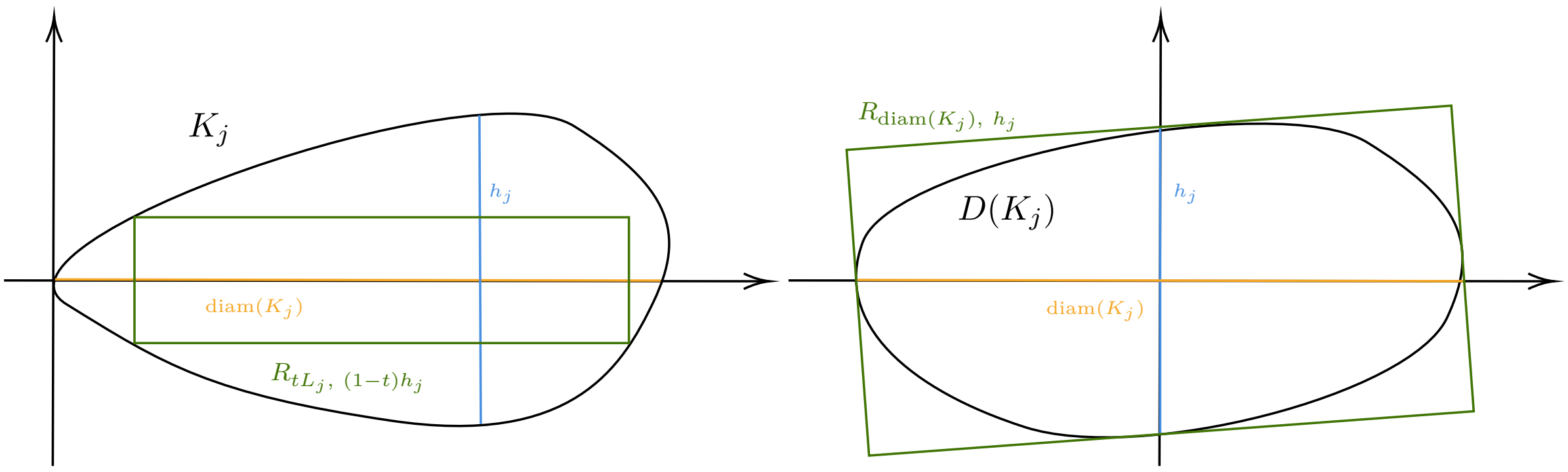
    Since $\diam(K_j)=1$, we assume that one of the chords realizing the diameter is $S=(0,1)$. Let $h_j$ be the length of the largest chord of $K_j$, perpendicular to $S$. Then, if $K_j\rightarrow S$, we have $h_j\rightarrow 0$. By definition, $h_j$ is still the length of the largest vertical chord of $D(K_j)$ (see Figure \ref{esistenza minimo}). Starting from these two chords, we want to construct a rectangle inside $K_j$ and one outside $D(K_j)$. Consider one vertical chord in $K_j$ with length $h_j$. By construction at least one of the endpoints of the segment $S$ is at a distance greater than $1/2$ from this chord, we denote this distance by $L_j$. Since $K_j$ is convex, we have that for all $t\in(0,1)$ the set $K_j$ contains a rectangle with sides $tL_j$ and $(1-t)h_j$ (see Figure \ref{esistenza minimo} on the left). Then, by the monotonicity of $\lambda_p$, \eqref{BrascoUpper} and $L_j\geq1/2$ we have
    \begin{equation}\label{stima K_j}
        \lambda_p(K_j)\leq\lambda_p(R_{tL_j,(1-t)h_j})\leq\left(\frac{1}{tL_j}+\frac{1}{(1-t)h_j} \right)^p\lambda_p(S)\leq\left(\frac{2}{t}+\frac{1}{(1-t)h_j}\right)^p\lambda_p(S).
    \end{equation}
    By the definition of these chords, $D(K_j)$ is contained in a rectangle with sides $\diam(K_j)$ and $h_j$ (note that we may need to rotate this rectangle, see Figure \ref{esistenza minimo} on the right). Then by the monotonicity of $\lambda_p$ and \eqref{BrascoLower} we have
    \begin{equation}\label{stima D(K_j)}
        \lambda_p(D(K_j))\geq\lambda_p(R_{1,h_j})\geq\frac{\lambda_p(S)}{h_j^p}.
    \end{equation}
    Then, choosing $t=\sqrt{h_j}$ in \eqref{stima K_j} and combining this estimate with \eqref{stima D(K_j)}, we find that
    \begin{equation*}
        \frac{\lambda_p(D(K_j))}{\lambda_p(K_j)}\rightarrow1.
    \end{equation*}
    The case $p=1$ can be proved in the same way, recalling the following estimates for a rectangle $R_{a,b}$ with sides $a$ and $b$
    \begin{equation*}
        \frac{2}{b}\leq h(R_{a,b})\leq 2\left(\frac{1}{a}+\frac{1}{b}\right).
    \end{equation*}
\end{proof}
\begin{proof}[Proof of Theorem \ref{Teo Pol Reg}]
    Let $p\geq1$. Since the functional is invariant under dilatation and translation, we can assume that $P_N$ is the regular $N$-gon centered at the origin with inradius $r({P_N})=1$. When $N$ is an even number, then $P_N$ is centrally symmetric with respect to the origin, then $D(P_N)=P_N$ and \eqref{N pari} holds. Now assume that $N$ is odd. Then the intersection $P_N\,\cap\,(-P_N)$ is the regular $2N$-gon, centered at the origin, with unit inradius. Then, in our notation, we have $P_{2N}=P_N\,\cap\,(-P_N)$ (see Figure \ref{intersezione}). 
    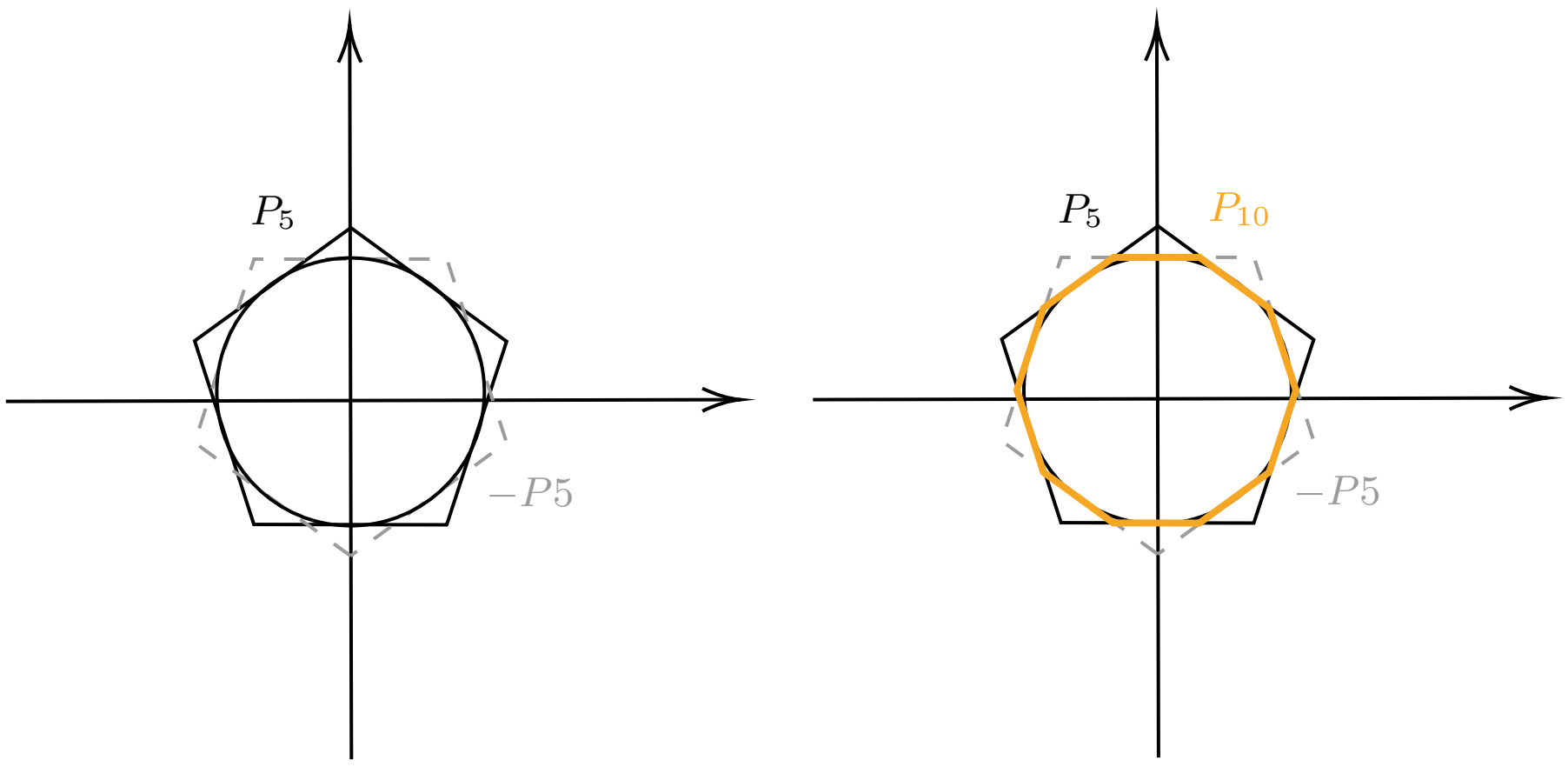
\begin{figure} 
    \centering

\tikzset{every picture/.style={line width=0.75pt}} %set default line width to 0.75pt        

\begin{tikzpicture}[x=0.75pt,y=0.75pt,yscale=-1,xscale=1]

%Straight Lines [id:da008878334958351886] 
\draw    (160.11,224.54) -- (159.61,14.54) ;
\draw [shift={(159.61,12.54)}, rotate = 89.86] [color={rgb, 255:red, 0; green, 0; blue, 0 }  ][line width=0.75]    (10.93,-3.29) .. controls (6.95,-1.4) and (3.31,-0.3) .. (0,0) .. controls (3.31,0.3) and (6.95,1.4) .. (10.93,3.29)   ;
%Shape: Boxed Line [id:dp43743636682388576] 
\draw    (60.36,121.29) -- (270.36,120.79) ;
\draw [shift={(272.36,120.79)}, rotate = 179.86] [color={rgb, 255:red, 0; green, 0; blue, 0 }  ][line width=0.75]    (10.93,-3.29) .. controls (6.95,-1.4) and (3.31,-0.3) .. (0,0) .. controls (3.31,0.3) and (6.95,1.4) .. (10.93,3.29)   ;
%Shape: Regular Polygon [id:dp026585773756445774] 
\draw   (204.91,103.99) -- (187.62,156.89) -- (131.96,156.79) -- (114.86,103.83) -- (159.94,71.19) -- cycle ;
%Shape: Regular Polygon [id:dp8363413224693609] 
\draw  [color={rgb, 255:red, 155; green, 155; blue, 155 }  ,draw opacity=1 ][dash pattern={on 4.5pt off 4.5pt}] (159.89,165.88) -- (114.84,133.19) -- (132.01,80.25) -- (187.67,80.22) -- (204.9,133.14) -- cycle ;
%Shape: Circle [id:dp9732806091729065] 
\draw   (121.24,118.54) .. controls (121.24,97.21) and (138.53,79.91) .. (159.86,79.91) .. controls (181.19,79.91) and (198.49,97.21) .. (198.49,118.54) .. controls (198.49,139.87) and (181.19,157.16) .. (159.86,157.16) .. controls (138.53,157.16) and (121.24,139.87) .. (121.24,118.54) -- cycle ;
%Straight Lines [id:da5348387347261513] 
\draw    (393.11,224.04) -- (392.61,14.04) ;
\draw [shift={(392.61,12.04)}, rotate = 89.86] [color={rgb, 255:red, 0; green, 0; blue, 0 }  ][line width=0.75]    (10.93,-3.29) .. controls (6.95,-1.4) and (3.31,-0.3) .. (0,0) .. controls (3.31,0.3) and (6.95,1.4) .. (10.93,3.29)   ;
%Shape: Boxed Line [id:dp3554158814360484] 
\draw    (293.36,120.79) -- (503.36,120.29) ;
\draw [shift={(505.36,120.29)}, rotate = 179.86] [color={rgb, 255:red, 0; green, 0; blue, 0 }  ][line width=0.75]    (10.93,-3.29) .. controls (6.95,-1.4) and (3.31,-0.3) .. (0,0) .. controls (3.31,0.3) and (6.95,1.4) .. (10.93,3.29)   ;
%Shape: Regular Polygon [id:dp2918307868063319] 
\draw   (437.91,103.49) -- (420.62,156.39) -- (364.96,156.29) -- (347.86,103.33) -- (392.94,70.69) -- cycle ;
%Shape: Regular Polygon [id:dp43115474890465333] 
\draw  [color={rgb, 255:red, 155; green, 155; blue, 155 }  ,draw opacity=1 ][dash pattern={on 4.5pt off 4.5pt}] (392.89,165.38) -- (347.84,132.69) -- (365.01,79.75) -- (420.67,79.72) -- (437.9,132.64) -- cycle ;
%Shape: Circle [id:dp2032074575654269] 
\draw   (354.24,118.04) .. controls (354.24,96.71) and (371.53,79.41) .. (392.86,79.41) .. controls (414.19,79.41) and (431.49,96.71) .. (431.49,118.04) .. controls (431.49,139.37) and (414.19,156.66) .. (392.86,156.66) .. controls (371.53,156.66) and (354.24,139.37) .. (354.24,118.04) -- cycle ;
%Shape: Path Data [id:dp41162030278487605] 
\draw  [color={rgb, 255:red, 245; green, 166; blue, 35 }  ,draw opacity=1 ][line width=1.5]  (432.78,118.09) -- (425.05,141.75) -- (404.92,156.39) -- (380.03,156.34) -- (359.89,141.72) -- (352.24,118.04) -- (359.91,94.36) -- (380.08,79.77) -- (404.97,79.75) -- (425.08,94.42) -- (432.78,118.09) -- cycle ;

% Text Node
\draw (129.5,60.4) node [anchor=north west][inner sep=0.75pt]  [font=\footnotesize]  {$P_{5}$};
% Text Node
\draw (197.5,141.9) node [anchor=north west][inner sep=0.75pt]  [font=\footnotesize,color={rgb, 255:red, 155; green, 155; blue, 155 }  ,opacity=1 ]  {$-P5$};
% Text Node
\draw (362.5,59.9) node [anchor=north west][inner sep=0.75pt]  [font=\footnotesize]  {$P_{5}$};
% Text Node
\draw (430.5,141.4) node [anchor=north west][inner sep=0.75pt]  [font=\footnotesize,color={rgb, 255:red, 155; green, 155; blue, 155 }  ,opacity=1 ]  {$-P5$};
% Text Node
\draw (406,59.4) node [anchor=north west][inner sep=0.75pt]  [font=\footnotesize,color={rgb, 255:red, 245; green, 166; blue, 35 }  ,opacity=1 ]  {$P_{10}$};

\end{tikzpicture}
    \caption{The polygons $P_N$, $-P_N$ and $P_{2N}=P_N\,\cap\,(-P_N)$ with $N=5$.}
    \label{intersezione}
    \end{figure}
    Since $D(P_N)$ is also a regular $2N$-gon centered at the origin, we have that $D(P_N)$ is a dilatation of $P_{2N}$, where the homothety factor is the inradius, namely
    \begin{equation}\label{omotetia}
        D(P_N)=r({D(P_N)})P_{2N}.
    \end{equation}
    From our normalization on the inradius, the length of the sides of $P_N$ is $l(P_N)=2\tan(\pi/N)$, then $l(D(P_N))=\tan(\pi/N)$ and, if we divide $D(P_N)$ in $2N$ isosceles triangles, the central angle is $\pi/N$ (see Figure \ref{inraggio}).
    Then, looking at the triangle on the right in Figure \ref{inraggio}, the inradius is given by
    \begin{equation*}
        r({D(P_N)})=\frac{\tan(\pi/N)}{2\tan(\pi/(2N))}=\frac{1+\cos(\pi/N)}{2\cos(\pi/N)}.
    \end{equation*}
    Then, from \eqref{omotetia} we find
    \begin{equation*}
        D(P_N)=\frac{1+\cos(\pi/N)}{2\cos(\pi/N)}P_{2N}.
    \end{equation*}
    Since $P_{2N}=P_N\,\cap\,(-P_N)\subset P_N$, we have $\lambda_p(P_{2N})>\lambda_p(P_N)$, then
    \begin{equation*}
        \lambda_p(D(P_N))=\left(\frac{1+\cos(\pi/N)}{2\cos(\pi/N)}\right)^{-p}\lambda_p(P_{2N})>\left(\frac{1+\cos(\pi/N)}{2\cos(\pi/N)}\right)^{-p}\lambda_p(P_N).
    \end{equation*}
    The latter is
    \begin{equation*}
        \frac{\lambda_p(D(P_N))}{\lambda_p(P_N)}> \left(\frac{2\cos(\pi/N)}{1+\cos(\pi/N)}\right)^p=:a_{p,N}.
    \end{equation*}
    Since $a_{p,N}$ is an increasing sequence in $N$, we have that for all $N\geq5$ odd,
    \begin{equation}\label{Dis P_N}
        \frac{\lambda_p(D(P_N))}{\lambda_p(P_N)}>a_{p,N}\geq a_{p,5}=\left(\frac{2}{\sqrt{5}} \right)^p.
    \end{equation}
    From the normalization on the inradius, we have $|P_3|=3\sqrt{3}$. Then, from the Faber-Krahn inequality \eqref{fkp} we have
    \begin{equation}\label{FK}
        \lambda_p(P_3)\geq\left(\frac{\pi}{3\sqrt{3}} \right)^\frac{p}{2}\lambda_p(B_1).
    \end{equation}
    Moreover, from the equality case of the Rogers-Shephard inequality, $D(P_3)$ is the regular hexagon, centered at the origin, with inradius $r({D(P_3)})=3/2$. Then $B_\frac{3}{2}\subset D(P_3)$ and
    \begin{equation}\label{Dis D(P_3)}
        \lambda_p(D(P_3))<\lambda_p(B_\frac{3}{2})=\left(\frac{2}{3} \right)^p\lambda_p(B_1).
    \end{equation}
    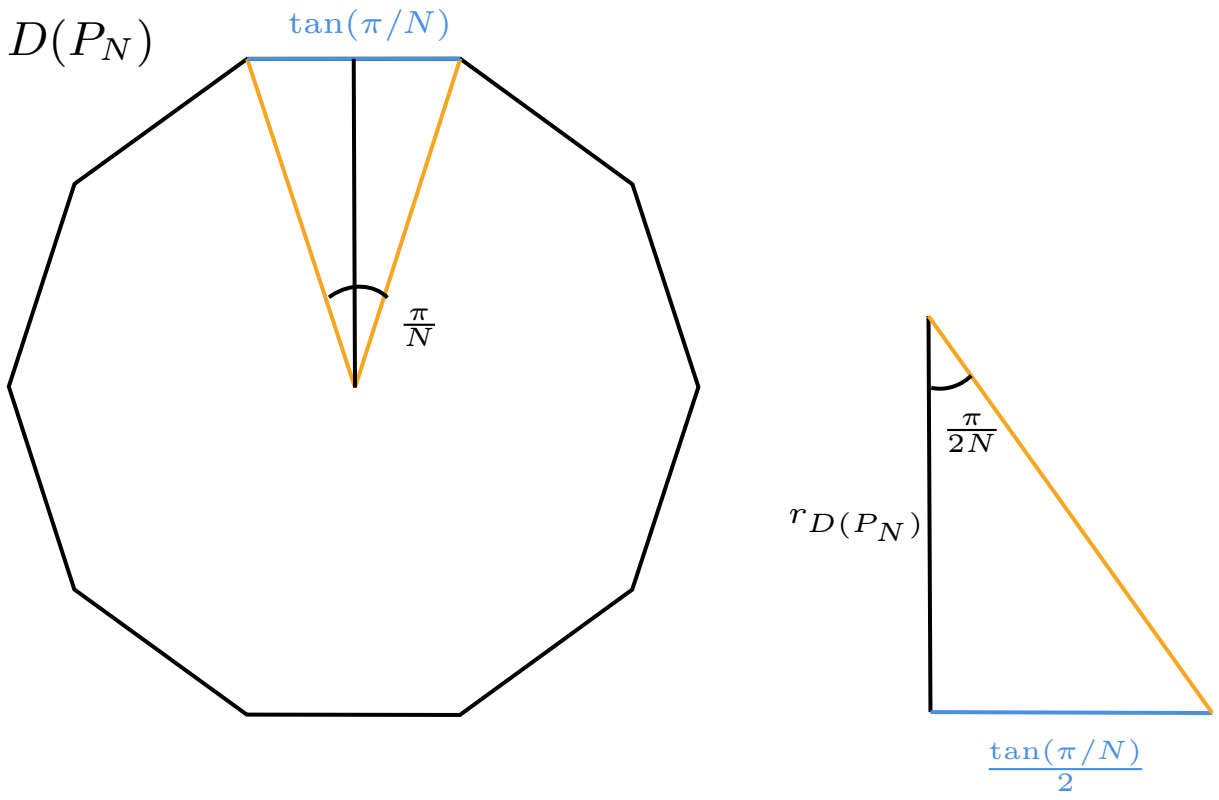
\begin{figure}
        \centering

\tikzset{every picture/.style={line width=0.75pt}} %set default line width to 0.75pt        

\begin{tikzpicture}[x=0.75pt,y=0.75pt,yscale=-1,xscale=1]

%Shape: Path Data [id:dp006434449259281161] 
\draw   (242.6,128.5) -- (225.99,179.33) -- (182.74,210.78) -- (129.27,210.69) -- (86,179.28) -- (69.56,128.39) -- (86.06,77.53) -- (129.37,46.18) -- (182.84,46.15) -- (226.05,77.65) -- (242.6,128.5) -- cycle ;
%Straight Lines [id:da3309273495635293] 
\draw [color={rgb, 255:red, 245; green, 166; blue, 35 }  ,draw opacity=1 ]   (129.37,46.18) -- (156.43,128.66) ;
%Straight Lines [id:da669422725777991] 
\draw [color={rgb, 255:red, 245; green, 166; blue, 35 }  ,draw opacity=1 ]   (156.43,128.66) -- (182.84,46.15) ;
%Straight Lines [id:da8817681760270217] 
\draw [color={rgb, 255:red, 74; green, 144; blue, 226 }  ,draw opacity=1 ]   (129.37,46.18) -- (182.84,46.15) ;
%Shape: Arc [id:dp4754409543844125] 
\draw  [draw opacity=0] (149.93,106.02) .. controls (150.17,105.84) and (150.41,105.66) .. (150.66,105.49) .. controls (155.37,102.35) and (161.24,102.7) .. (164.57,106.08) -- (156.11,113.65) -- cycle ; \draw   (149.93,106.02) .. controls (150.17,105.84) and (150.41,105.66) .. (150.66,105.49) .. controls (155.37,102.35) and (161.24,102.7) .. (164.57,106.08) ;  
%Straight Lines [id:da6562673282800162] 
\draw    (156.11,46.16) -- (156.43,128.66) ;
%Straight Lines [id:da23743574855129612] 
\draw    (300.33,110.7) -- (300.83,210.06) ;
%Straight Lines [id:da5639213631760053] 
\draw [color={rgb, 255:red, 74; green, 144; blue, 226 }  ,draw opacity=1 ]   (300.83,210.06) -- (371.53,210.3) ;
%Straight Lines [id:da6658486636546652] 
\draw [color={rgb, 255:red, 245; green, 166; blue, 35 }  ,draw opacity=1 ]   (300.33,110.7) -- (371.53,210.3) ;
%Shape: Arc [id:dp41354913293646944] 
\draw  [draw opacity=0] (311.06,125.66) .. controls (310.84,125.87) and (310.62,126.07) .. (310.39,126.26) .. controls (307.62,128.58) and (304.11,129.38) .. (301.01,128.7) -- (304.1,118.73) -- cycle ; \draw   (311.06,125.66) .. controls (310.84,125.87) and (310.62,126.07) .. (310.39,126.26) .. controls (307.62,128.58) and (304.11,129.38) .. (301.01,128.7) ;  

% Text Node
\draw (67.55,34.74) node [anchor=north west][inner sep=0.75pt]  [font=\footnotesize]  {$D( P_{N})$};
% Text Node
\draw (138.14,32.19) node [anchor=north west][inner sep=0.75pt]  [font=\tiny,color={rgb, 255:red, 74; green, 144; blue, 226 }  ,opacity=1 ]  {$\tan( \pi /N)$};
% Text Node
\draw (165.52,107.38) node [anchor=north west][inner sep=0.75pt]  [font=\tiny]  {$\frac{\pi }{N}$};
% Text Node
\draw (263.62,157.76) node [anchor=north west][inner sep=0.75pt]  [font=\tiny]  {$r_{D( P_{N})}$};
% Text Node
\draw (312.36,215.4) node [anchor=north west][inner sep=0.75pt]  [font=\tiny,color={rgb, 255:red, 74; green, 144; blue, 226 }  ,opacity=1 ]  {$\frac{\tan( \pi /N)}{2}$};
% Text Node
\draw (301.92,133.78) node [anchor=north west][inner sep=0.75pt]  [font=\tiny]  {$\frac{\pi }{2N}$};

\end{tikzpicture}
        \caption{The polygon $D(P_N)$ and its inradius $r({D(P_N)})$.}
        \label{inraggio}
    \end{figure}
    Combining \eqref{Dis P_N}-\eqref{FK}-\eqref{Dis D(P_3)}, we have
    \begin{equation*}
        \frac{\lambda_p(D(P_3))}{\lambda_p(P_3)}<\left(\frac{2}{3^\frac{1}{4}\pi^\frac{1}{2}}\right)^p<\left(\frac{2}{\sqrt{5}} \right)^p<\frac{\lambda_p(D(P_N))}{\lambda_p(P_N)}.
    \end{equation*}
\end{proof}
\begin{oss}\label{Triangoli assottigliati}
    As explained in the introduction, in the Rogers-Shephard inequality \eqref{Rogers Shephard} the maximum of the quotient is attained at any triangle (simplex in general dimension), since the functional that they consider is invariant under affine transformations. However this is not the case when the volume is replaced by $\lambda_p$, $p\geq1$. From the same estimates used in the proof of Theorem \ref{Teo Min} for a rectangle inside and one outside the convex set, it follows that if $T$ is an isosceles triangle, with base $b$ and height $h$, then keeping $h$ fixed and sending $b\rightarrow0^+$ the quotient $\lambda_p(D(T))/\lambda_p(T)$ tends to $1$, which is the maximum value of the functional.
\end{oss}
We prove now Theorem \ref{Cheeger tra triangoli}.
\begin{proof}[Proof of Theorem \ref{Cheeger tra triangoli}]
    Let $T\subset\R^2$ be a triangle with inradius $r(T)$ and incenter $x_T$. For $t\in[0,r(T)]$, we define the inner parallel set of $T$ as
    \begin{equation*}
        T_t=x_T+\left(1-\frac{t}{r(T)}\right)(T-x_T).
    \end{equation*}
    Since the functional is invariant under translation of the domain, we will assume $x_T=(0,0)$. Moreover, since the functional is invariant under dilatation of the set, we will assume the following (see Figure \ref{T e D(T)})
    \begin{equation*}
        P:=P(T)=a+b+c=2,\quad a\leq b\leq c.
    \end{equation*}
    For brevity we introduce $x=1-a$, $y=1-b$, $z=1-c$, then from the previous assumptions $x\geq y\geq z>0$ and $x+y+z=1$. Heron's formula gives 
    \begin{equation}\label{area}
        A:=|T|=\sqrt{\frac{P(T)}{2}\left(\frac{P(T)}{2}-a \right)\left(\frac{P(T)}{2}-b \right)\left(\frac{P(T)}{2}-c \right)}=\sqrt{xyz}.
    \end{equation}
    Moreover
    \begin{equation*}
        r(T)=\frac{2A}{P}=\sqrt{xyz}, \quad T_t=\left(1-\frac{t}{\sqrt{xyz}}\right)T.
    \end{equation*}
    Now we want to write $h(T)$ applying Theorem \ref{Kawhol-Lachand-Robert}. Then $|T_t|=\pi t^2$ is equivalent to
    \begin{equation*}
        \left(1-\frac{t}{\sqrt{xyz}}\right)^2A=\pi t^2.
    \end{equation*}
    The solutions of this equation are
    \begin{equation*}
        t_{\pm}(T)=\frac{-A\pm A\sqrt{A\pi}}{\pi A-1}.
    \end{equation*}
    Since $P=2$, the isoperimetric inequality gives $0<t_+(T)<A<t_-(T)$, then
    \begin{equation}\label{Cheeger T}
        t^*(T)=t_+(T)=\frac{A}{\sqrt{A\pi}+1} \quad\text{ and }\quad h(T)=\frac{\sqrt{A\pi}+1}{A}.
    \end{equation}
    Moreover, from the equality case in the Rogers-Shephard inequality we have $|D(T)|=3A/2$ and by definition $P(D(T))=P=2$ (see Figure \ref{T e D(T)}).\\
    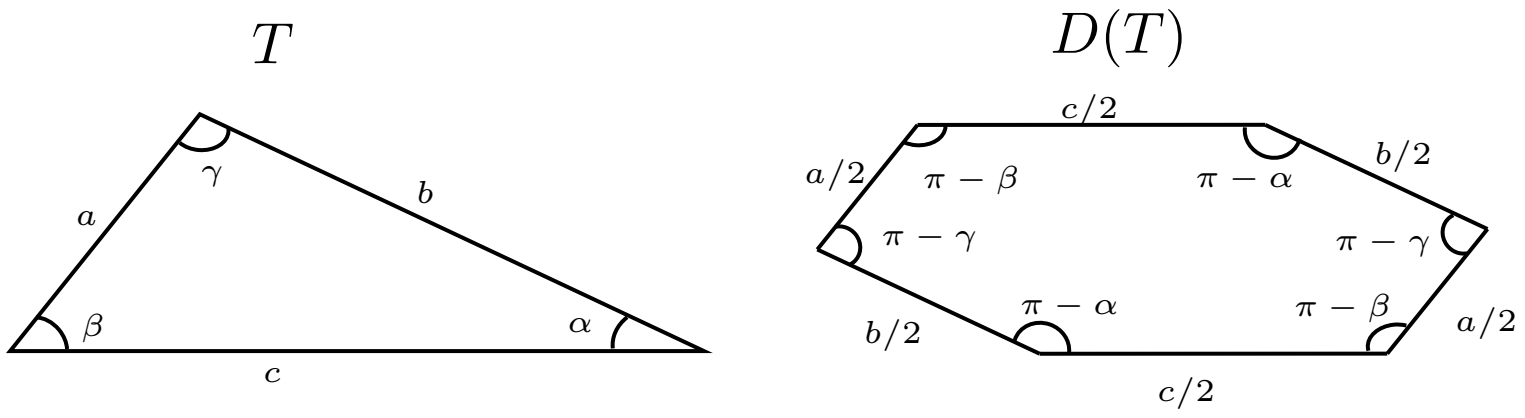
\begin{figure}
    \centering

\tikzset{every picture/.style={line width=0.75pt}} %set default line width to 0.75pt        

\begin{tikzpicture}[x=0.75pt,y=0.75pt,yscale=-1,xscale=1]

%Shape: Triangle [id:dp30627247055165197] 
\draw   (117.5,50.09) -- (244,109.5) -- (69.89,109.5) -- cycle ;
%Shape: Arc [id:dp8147173826996221] 
\draw  [draw opacity=0] (221.12,108.83) .. controls (220.78,106.07) and (222.08,103.02) .. (224.73,101.01) .. controls (224.73,101.01) and (224.73,101.01) .. (224.73,101.01) -- (229.15,106.84) -- cycle ; \draw   (221.12,108.83) .. controls (220.78,106.07) and (222.08,103.02) .. (224.73,101.01) .. controls (224.73,101.01) and (224.73,101.01) .. (224.73,101.01) ;  
%Shape: Arc [id:dp8428254589977142] 
\draw  [draw opacity=0] (76.4,101.08) .. controls (78.33,101.08) and (80.53,102.18) .. (82.17,104.16) .. controls (83.41,105.67) and (84.08,107.4) .. (84.17,108.98) -- (78.23,107.41) -- cycle ; \draw   (76.4,101.08) .. controls (78.33,101.08) and (80.53,102.18) .. (82.17,104.16) .. controls (83.41,105.67) and (84.08,107.4) .. (84.17,108.98) ;  
%Shape: Arc [id:dp4811286454205881] 
\draw  [draw opacity=0] (124.64,53.68) .. controls (124.68,53.93) and (124.69,54.19) .. (124.67,54.46) .. controls (124.48,57.27) and (121.18,59.33) .. (117.31,59.07) .. controls (115.36,58.93) and (113.64,58.24) .. (112.43,57.22) -- (117.66,53.98) -- cycle ; \draw   (124.64,53.68) .. controls (124.68,53.93) and (124.69,54.19) .. (124.67,54.46) .. controls (124.48,57.27) and (121.18,59.33) .. (117.31,59.07) .. controls (115.36,58.93) and (113.64,58.24) .. (112.43,57.22) ;  
%Straight Lines [id:da7280216989123022] 
\draw    (328.22,110.17) -- (415.44,110.14) ;
%Straight Lines [id:da15358088655192959] 
\draw    (272.43,84.01) -- (297.57,52.76) ;
%Shape: Boxed Line [id:dp8571463162574221] 
\draw    (415.44,110.14) -- (440.59,78.88) ;
%Straight Lines [id:da20983766780623614] 
\draw    (272.43,84.01) -- (328.22,110.17) ;
%Shape: Boxed Line [id:dp28843462767205996] 
\draw    (384.79,52.73) -- (440.59,78.88) ;
%Straight Lines [id:da9045956699679935] 
\draw    (297.57,52.76) -- (384.79,52.73) ;
%Shape: Arc [id:dp552008644325562] 
\draw  [draw opacity=0] (321.79,107.4) .. controls (321.84,107.15) and (321.91,106.9) .. (321.99,106.65) .. controls (323.13,103.28) and (327.04,101.56) .. (330.71,102.8) .. controls (333.91,103.88) and (335.89,106.85) .. (335.6,109.83) -- (328.65,108.9) -- cycle ; \draw   (321.79,107.4) .. controls (321.84,107.15) and (321.91,106.9) .. (321.99,106.65) .. controls (323.13,103.28) and (327.04,101.56) .. (330.71,102.8) .. controls (333.91,103.88) and (335.89,106.85) .. (335.6,109.83) ;  
%Shape: Arc [id:dp4891158112699794] 
\draw  [draw opacity=0] (276.85,78.34) .. controls (278.64,77.92) and (280.67,78.56) .. (281.98,80.16) .. controls (283.78,82.35) and (283.58,85.5) .. (281.52,87.19) .. controls (281.26,87.4) and (280.99,87.58) .. (280.7,87.73) -- (278.26,83.22) -- cycle ; \draw   (276.85,78.34) .. controls (278.64,77.92) and (280.67,78.56) .. (281.98,80.16) .. controls (283.78,82.35) and (283.58,85.5) .. (281.52,87.19) .. controls (281.26,87.4) and (280.99,87.58) .. (280.7,87.73) ;  
%Shape: Arc [id:dp9510785264663018] 
\draw  [draw opacity=0] (304.56,52.46) .. controls (304.6,52.72) and (304.61,52.98) .. (304.59,53.24) .. controls (304.4,56.05) and (301.1,58.11) .. (297.22,57.85) .. controls (296.11,57.77) and (295.07,57.51) .. (294.15,57.11) -- (297.57,52.76) -- cycle ; \draw   (304.56,52.46) .. controls (304.6,52.72) and (304.61,52.98) .. (304.59,53.24) .. controls (304.4,56.05) and (301.1,58.11) .. (297.22,57.85) .. controls (296.11,57.77) and (295.07,57.51) .. (294.15,57.11) ;  
%Shape: Arc [id:dp14443444888312607] 
\draw  [draw opacity=0] (410.73,109.41) .. controls (410.65,109.16) and (410.6,108.9) .. (410.58,108.64) .. controls (410.3,105.84) and (413.21,103.26) .. (417.08,102.88) .. controls (418.19,102.77) and (419.26,102.86) .. (420.23,103.1) -- (417.57,107.96) -- cycle ; \draw   (410.73,109.41) .. controls (410.65,109.16) and (410.6,108.9) .. (410.58,108.64) .. controls (410.3,105.84) and (413.21,103.26) .. (417.08,102.88) .. controls (418.19,102.77) and (419.26,102.86) .. (420.23,103.1) ;  
%Shape: Arc [id:dp9714884691858465] 
\draw  [draw opacity=0] (435.46,84.96) .. controls (433.64,85.31) and (431.65,84.58) .. (430.41,82.92) .. controls (428.7,80.66) and (429.05,77.52) .. (431.17,75.92) .. controls (431.44,75.72) and (431.72,75.56) .. (432.01,75.42) -- (434.26,80.02) -- cycle ; \draw   (435.46,84.96) .. controls (433.64,85.31) and (431.65,84.58) .. (430.41,82.92) .. controls (428.7,80.66) and (429.05,77.52) .. (431.17,75.92) .. controls (431.44,75.72) and (431.72,75.56) .. (432.01,75.42) ;  
%Shape: Arc [id:dp8621408336793914] 
\draw  [draw opacity=0] (393.47,56.2) .. controls (393.41,56.45) and (393.34,56.7) .. (393.24,56.94) .. controls (392.01,60.28) and (388.05,61.89) .. (384.41,60.54) .. controls (381.25,59.36) and (379.36,56.34) .. (379.73,53.38) -- (386.65,54.5) -- cycle ; \draw   (393.47,56.2) .. controls (393.41,56.45) and (393.34,56.7) .. (393.24,56.94) .. controls (392.01,60.28) and (388.05,61.89) .. (384.41,60.54) .. controls (381.25,59.36) and (379.36,56.34) .. (379.73,53.38) ;  

% Text Node
\draw (84.89,72.9) node [anchor=north west][inner sep=0.75pt]  [font=\tiny]  {$a$};
% Text Node
\draw (170.39,65.4) node [anchor=north west][inner sep=0.75pt]  [font=\tiny]  {$b$};
% Text Node
\draw (131.89,112.4) node [anchor=north west][inner sep=0.75pt]  [font=\tiny]  {$c$};
% Text Node
\draw (208.24,99.72) node [anchor=north west][inner sep=0.75pt]  [font=\tiny]  {$\alpha $};
% Text Node
\draw (86.24,98.57) node [anchor=north west][inner sep=0.75pt]  [font=\tiny]  {$\beta $};
% Text Node
\draw (116.24,61.57) node [anchor=north west][inner sep=0.75pt]  [font=\tiny]  {$\gamma $};
% Text Node
\draw (356.22,114.4) node [anchor=north west][inner sep=0.75pt]  [font=\tiny]  {$c/2$};
% Text Node
\draw (282.72,100.07) node [anchor=north west][inner sep=0.75pt]  [font=\tiny]  {$b/2$};
% Text Node
\draw (267.74,59.9) node [anchor=north west][inner sep=0.75pt]  [font=\tiny]  {$a/2$};
% Text Node
\draw (331.89,43.4) node [anchor=north west][inner sep=0.75pt]  [font=\tiny]  {$c/2$};
% Text Node
\draw (410.72,55.07) node [anchor=north west][inner sep=0.75pt]  [font=\tiny]  {$b/2$};
% Text Node
\draw (431.07,96.9) node [anchor=north west][inner sep=0.75pt]  [font=\tiny]  {$a/2$};
% Text Node
\draw (321.82,93.6) node [anchor=north west][inner sep=0.75pt]  [font=\tiny]  {$\pi -\alpha $};
% Text Node
\draw (287.02,76.4) node [anchor=north west][inner sep=0.75pt]  [font=\tiny]  {$\pi -\gamma $};
% Text Node
\draw (297.42,61.6) node [anchor=north west][inner sep=0.75pt]  [font=\tiny]  {$\pi -\beta $};
% Text Node
\draw (390.62,93.6) node [anchor=north west][inner sep=0.75pt]  [font=\tiny]  {$\pi -\beta $};
% Text Node
\draw (400.82,77.6) node [anchor=north west][inner sep=0.75pt]  [font=\tiny]  {$\pi -\gamma $};
% Text Node
\draw (365.82,61.6) node [anchor=north west][inner sep=0.75pt]  [font=\tiny]  {$\pi -\alpha $};
% Text Node
\draw (129.02,25.8) node [anchor=north west][inner sep=0.75pt]    {$T$};
% Text Node
\draw (329.42,22.2) node [anchor=north west][inner sep=0.75pt]    {$D( T)$};

\end{tikzpicture}
    \caption{On the left, the triangle $T$; on the right, its difference body $D(T)=T/2+(-T)/2$.}
    \label{T e D(T)}
    \end{figure}
    The next step is to find $h(D(T))$. To do this, we observe that since $E=D(T)$ is as a centrally symmetric hexagon (as in Figure \ref{T e D(T)}), then there are two possibilities:
    \begin{itemize}
        \item[(\textit{i})] there exists $t_0\in(0,r(E))$ such that $E_t$ is a hexagon for all $t\in[0,t_0]$, while $E_t$ is a parallelogram for all $t\in(t_0,r(E))$,
        \item[(\textit{ii})] the inner parallel set $E_t$ is a hexagon for all $t\in[0,r(E))$.
    \end{itemize}
    An example of (\textit{i}) is given in Figure \ref{inner parallel}, where the level considered is $t$ of Theorem \ref{Kawhol-Lachand-Robert}. An example of (\textit{ii}) is the regular hexagon, for instance. It is clear that, in the case (\textit{i}), the two sides of $D(T)$ that disappear for $t>t_0$ are the shortest ones, namely those of length $a/2$. Then, if we denote by $a(t)$, $b(t)$, $c(t)$ the lengths of the sides of $D(T)_t$ corresponding to $a$, $b$, $c$ respectively, to find $t_0$ we have to solve $a(t)=0$. 
    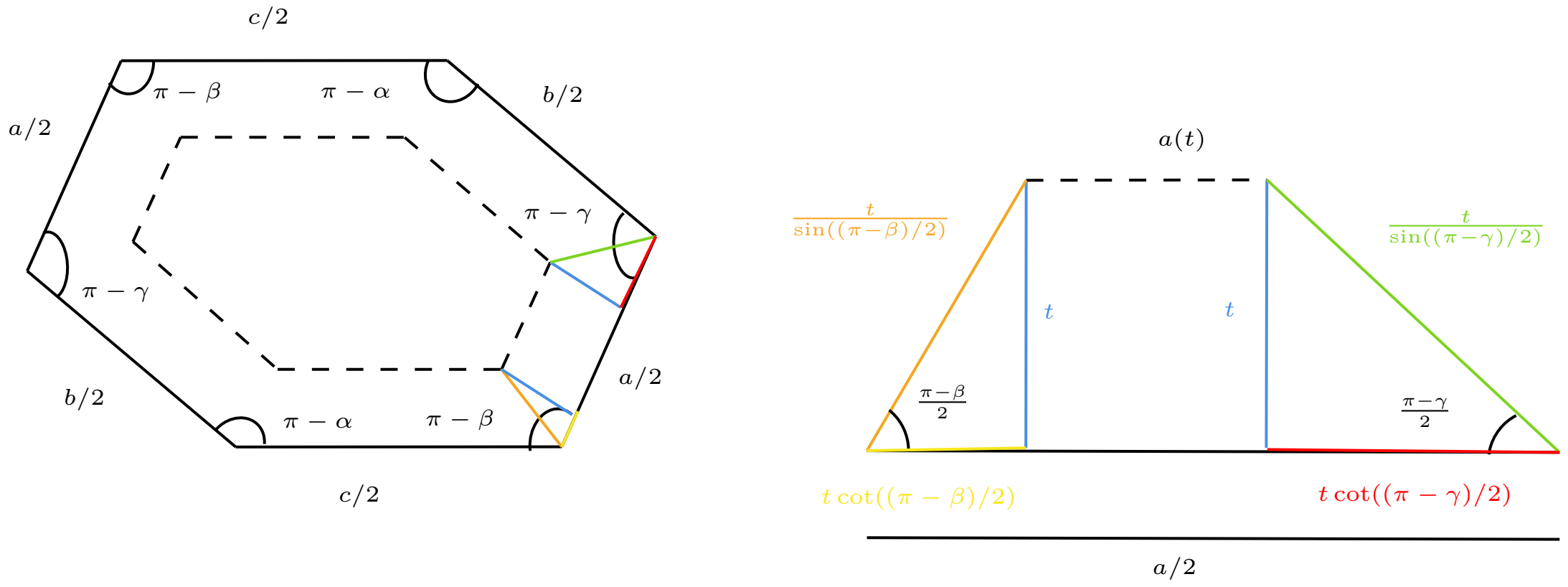
\begin{figure}
    \centering

\tikzset{every picture/.style={line width=0.75pt}} %set default line width to 0.75pt        

\begin{tikzpicture}[x=1.2pt,y=1.2pt,yscale=-1,xscale=1]

%Straight Lines [id:da3303774900012293] 
\draw    (210.39,139.41) -- (281.67,139.37) ;
%Straight Lines [id:da012714988707787533] 
\draw    (164.79,100.96) -- (185.34,55.01) ;
%Shape: Boxed Line [id:dp4266892600515413] 
\draw    (281.67,139.37) -- (302.22,93.42) ;
%Straight Lines [id:da3756803075764823] 
\draw    (164.79,100.96) -- (210.39,139.41) ;
%Shape: Boxed Line [id:dp010593101660059112] 
\draw    (256.62,54.96) -- (302.22,93.42) ;
%Straight Lines [id:da7817980081413209] 
\draw    (185.34,55.01) -- (256.62,54.96) ;
%Shape: Arc [id:dp39411522801557763] 
\draw  [draw opacity=0] (168.32,92.66) .. controls (169.81,91.96) and (171.51,92.9) .. (172.6,95.3) .. controls (174.07,98.52) and (173.91,103.14) .. (172.23,105.63) .. controls (172.03,105.92) and (171.81,106.17) .. (171.59,106.38) -- (169.56,99.8) -- cycle ; \draw   (168.32,92.66) .. controls (169.81,91.96) and (171.51,92.9) .. (172.6,95.3) .. controls (174.07,98.52) and (173.91,103.14) .. (172.23,105.63) .. controls (172.03,105.92) and (171.81,106.17) .. (171.59,106.38) ;  
%Shape: Arc [id:dp6651410867978105] 
\draw  [draw opacity=0] (192.43,54.8) .. controls (192.44,55.01) and (192.44,55.23) .. (192.43,55.44) .. controls (192.27,59.58) and (189.58,62.61) .. (186.41,62.22) .. controls (184.95,62.04) and (183.65,61.17) .. (182.68,59.87) -- (186.7,54.74) -- cycle ; \draw   (192.43,54.8) .. controls (192.44,55.01) and (192.44,55.23) .. (192.43,55.44) .. controls (192.27,59.58) and (189.58,62.61) .. (186.41,62.22) .. controls (184.95,62.04) and (183.65,61.17) .. (182.68,59.87) ;  
%Shape: Arc [id:dp4271302626694691] 
\draw  [draw opacity=0] (274.77,140.25) .. controls (274.74,140.04) and (274.72,139.83) .. (274.71,139.61) .. controls (274.49,135.49) and (276.87,131.7) .. (280.03,131.14) .. controls (281.48,130.89) and (282.84,131.36) .. (283.91,132.35) -- (280.43,138.61) -- cycle ; \draw   (274.77,140.25) .. controls (274.74,140.04) and (274.72,139.83) .. (274.71,139.61) .. controls (274.49,135.49) and (276.87,131.7) .. (280.03,131.14) .. controls (281.48,130.89) and (282.84,131.36) .. (283.91,132.35) ;  
%Shape: Arc [id:dp7288314588529353] 
\draw  [draw opacity=0] (298.03,102.36) .. controls (296.55,102.87) and (294.92,101.79) .. (293.9,99.36) .. controls (292.5,96.03) and (292.79,91.42) .. (294.52,89.06) .. controls (294.74,88.77) and (294.97,88.53) .. (295.21,88.33) -- (297.05,95.1) -- cycle ; \draw   (298.03,102.36) .. controls (296.55,102.87) and (294.92,101.79) .. (293.9,99.36) .. controls (292.5,96.03) and (292.79,91.42) .. (294.52,89.06) .. controls (294.74,88.77) and (294.97,88.53) .. (295.21,88.33) ;  
%Shape: Arc [id:dp13919278238511978] 
\draw  [draw opacity=0] (263.36,60.08) .. controls (263.26,60.27) and (263.14,60.47) .. (263.02,60.65) .. controls (260.97,63.83) and (257.07,64.91) .. (254.32,63.06) .. controls (251.86,61.41) and (251.15,57.96) .. (252.5,54.98) -- (258.04,57.3) -- cycle ; \draw   (263.36,60.08) .. controls (263.26,60.27) and (263.14,60.47) .. (263.02,60.65) .. controls (260.97,63.83) and (257.07,64.91) .. (254.32,63.06) .. controls (251.86,61.41) and (251.15,57.96) .. (252.5,54.98) ;  
%Shape: Arc [id:dp31672623611954964] 
\draw  [draw opacity=0] (205.97,135.72) .. controls (206.11,135.56) and (206.25,135.4) .. (206.41,135.25) .. controls (209.1,132.58) and (213.06,132.29) .. (215.26,134.59) .. controls (216.32,135.69) and (216.77,137.2) .. (216.66,138.76) -- (210.39,139.41) -- cycle ; \draw   (205.97,135.72) .. controls (206.11,135.56) and (206.25,135.4) .. (206.41,135.25) .. controls (209.1,132.58) and (213.06,132.29) .. (215.26,134.59) .. controls (216.32,135.69) and (216.77,137.2) .. (216.66,138.76) ;  
%Straight Lines [id:da7872709423093917] 
\draw  [dash pattern={on 4.5pt off 4.5pt}]  (219.54,122.45) -- (268.5,122.46) ;
%Straight Lines [id:da43101459110120066] 
\draw  [dash pattern={on 4.5pt off 4.5pt}]  (187.91,94.55) -- (219.54,122.48) ;
%Straight Lines [id:da4295128961840341] 
\draw  [dash pattern={on 4.5pt off 4.5pt}]  (247.31,71.75) -- (279.16,99.05) ;
%Straight Lines [id:da41034352952814357] 
\draw  [dash pattern={on 4.5pt off 4.5pt}]  (198.34,71.73) -- (247.31,71.75) ;
%Straight Lines [id:da7961203884630204] 
\draw  [dash pattern={on 4.5pt off 4.5pt}]  (187.91,94.55) -- (198.34,71.73) ;
%Straight Lines [id:da37322444878307615] 
\draw  [dash pattern={on 4.5pt off 4.5pt}]  (268.5,122.46) -- (279.16,99.05) ;

%Straight Lines [id:da6151141312165646] 
\draw [color={rgb, 255:red, 245; green, 166; blue, 35 }  ,draw opacity=1 ]   (268.5,122.46) -- (281.67,139.37) ;
%Straight Lines [id:da5009622585219474] 
\draw [color={rgb, 255:red, 74; green, 144; blue, 226 }  ,draw opacity=1 ]   (268.5,122.46) -- (283.91,132.35) ;
%Straight Lines [id:da21123404439630233] 
\draw [color={rgb, 255:red, 74; green, 144; blue, 226 }  ,draw opacity=1 ]   (383.21,81.14) -- (383.14,139.62) ;
%Straight Lines [id:da7171828396844289] 
\draw  [dash pattern={on 4.5pt off 4.5pt}]  (383.21,81.14) -- (435.83,81.04) ;
%Straight Lines [id:da058674249119087696] 
\draw    (348.38,140.23) -- (499.83,140.59) ;
%Straight Lines [id:da27403750255990966] 
\draw [color={rgb, 255:red, 245; green, 166; blue, 35 }  ,draw opacity=1 ]   (348.38,140.23) -- (383.21,81.14) ;
%Shape: Arc [id:dp8560211446160809] 
\draw  [draw opacity=0] (353.26,131.39) .. controls (353.48,131.56) and (353.7,131.74) .. (353.91,131.94) .. controls (356.13,133.97) and (357.38,136.93) .. (357.47,139.77) -- (349.87,138.67) -- cycle ; \draw   (353.26,131.39) .. controls (353.48,131.56) and (353.7,131.74) .. (353.91,131.94) .. controls (356.13,133.97) and (357.38,136.93) .. (357.47,139.77) ;  
%Straight Lines [id:da7398400659036596] 
\draw [color={rgb, 255:red, 74; green, 144; blue, 226 }  ,draw opacity=1 ]   (279.16,99.05) -- (294.58,108.94) ;
%Straight Lines [id:da054643341479043706] 
\draw [color={rgb, 255:red, 126; green, 211; blue, 33 }  ,draw opacity=1 ]   (279.16,99.05) -- (302.22,93.42) ;
%Straight Lines [id:da06640061800221941] 
\draw [color={rgb, 255:red, 74; green, 144; blue, 226 }  ,draw opacity=1 ]   (435.83,81.04) -- (435.7,139.58) ;
%Straight Lines [id:da4513177447439284] 
\draw [color={rgb, 255:red, 126; green, 211; blue, 33 }  ,draw opacity=1 ]   (435.83,81.04) -- (499.83,140.59) ;
%Shape: Arc [id:dp6497306116068704] 
\draw  [draw opacity=0] (484.38,141.04) .. controls (484.41,140.77) and (484.46,140.49) .. (484.51,140.21) .. controls (485.18,136.87) and (487.5,133.96) .. (490.33,132.54) -- (492.37,140.17) -- cycle ; \draw   (484.38,141.04) .. controls (484.41,140.77) and (484.46,140.49) .. (484.51,140.21) .. controls (485.18,136.87) and (487.5,133.96) .. (490.33,132.54) ;  
%Straight Lines [id:da6354419766654769] 
\draw [color={rgb, 255:red, 248; green, 231; blue, 28 }  ,draw opacity=1 ]   (281.67,139.37) -- (285.19,131.58) ;
%Straight Lines [id:da9374187919766599] 
\draw [color={rgb, 255:red, 255; green, 0; blue, 0 }  ,draw opacity=1 ]   (294.58,108.94) -- (302.22,93.42) ;
%Straight Lines [id:da40677260756208977] 
\draw [color={rgb, 255:red, 248; green, 231; blue, 28 }  ,draw opacity=1 ]   (348.38,140.23) -- (383.14,139.62) ;
%Straight Lines [id:da36474440894472526] 
\draw [color={rgb, 255:red, 255; green, 0; blue, 0 }  ,draw opacity=1 ]   (435.91,139.97) -- (499.83,140.59) ;
%Straight Lines [id:da027802061842959525] 
\draw    (348.38,159.23) -- (499.83,159.59) ;

% Text Node
\draw (231.9,146.63) node [anchor=north west][inner sep=0.75pt]  [font=\tiny]  {$c/2$};
% Text Node
\draw (171.83,125.55) node [anchor=north west][inner sep=0.75pt]  [font=\tiny]  {$b/2$};
% Text Node
\draw (159.59,66.49) node [anchor=north west][inner sep=0.75pt]  [font=\tiny]  {$a/2$};
% Text Node
\draw (212.02,42.23) node [anchor=north west][inner sep=0.75pt]  [font=\tiny]  {$c/2$};
% Text Node
\draw (276.44,59.39) node [anchor=north west][inner sep=0.75pt]  [font=\tiny]  {$b/2$};
% Text Node
\draw (293.07,120.9) node [anchor=north west][inner sep=0.75pt]  [font=\tiny]  {$a/2$};
% Text Node
\draw (219.65,131.06) node [anchor=north west][inner sep=0.75pt]  [font=\tiny]  {$\pi -\alpha $};
% Text Node
\draw (175.64,102.5) node [anchor=north west][inner sep=0.75pt]  [font=\tiny]  {$\pi -\gamma $};
% Text Node
\draw (191.25,58.87) node [anchor=north west][inner sep=0.75pt]  [font=\tiny]  {$\pi -\beta $};
% Text Node
\draw (250.89,130.28) node [anchor=north west][inner sep=0.75pt]  [font=\tiny]  {$\pi -\beta $};
% Text Node
\draw (272.38,85.41) node [anchor=north west][inner sep=0.75pt]  [font=\tiny]  {$\pi -\gamma $};
% Text Node
\draw (227.91,58.97) node [anchor=north west][inner sep=0.75pt]  [font=\tiny]  {$\pi -\alpha $};
% Text Node
\draw (409.87,162.52) node [anchor=north west][inner sep=0.75pt]  [font=\tiny]  {$a/2$};
% Text Node
\draw (357.81,124.88) node [anchor=north west][inner sep=0.75pt]  [font=\fontsize{0.58em}{0.46em}\selectfont]  {$\frac{\pi -\beta }{2}$};
% Text Node
\draw (386.07,107.41) node [anchor=north west][inner sep=0.75pt]  [font=\tiny]  {$\textcolor[rgb]{0.29,0.56,0.89}{t}$};
% Text Node
\draw (330.38,85.26) node [anchor=north west][inner sep=0.75pt]  [font=\tiny]  {$\textcolor[rgb]{0.96,0.65,0.14}{\frac{t}{\textcolor[rgb]{0.96,0.65,0.14}{\sin(}\textcolor[rgb]{0.96,0.65,0.14}{(}\textcolor[rgb]{0.96,0.65,0.14}{\pi -\beta }\textcolor[rgb]{0.96,0.65,0.14}{)}\textcolor[rgb]{0.96,0.65,0.14}{/2}\textcolor[rgb]{0.96,0.65,0.14}{)}}}$};
% Text Node
\draw (411.05,68.95) node [anchor=north west][inner sep=0.75pt]  [font=\tiny]  {$a( t)$};
% Text Node
\draw (463.31,126.88) node [anchor=north west][inner sep=0.75pt]  [font=\fontsize{0.58em}{0.46em}\selectfont]  {$\frac{\pi -\gamma }{2}$};
% Text Node
\draw (425.57,106.91) node [anchor=north west][inner sep=0.75pt]  [font=\tiny]  {$\textcolor[rgb]{0.29,0.56,0.89}{t}$};
% Text Node
\draw (460.65,86.86) node [anchor=north west][inner sep=0.75pt]  [font=\tiny,color={rgb, 255:red, 126; green, 211; blue, 33 }  ,opacity=1 ]  {$\textcolor[rgb]{0.49,0.83,0.13}{\frac{t}{\textcolor[rgb]{0.49,0.83,0.13}{\sin(( \pi -\gamma ) /2)}}}$};
% Text Node
\draw (337.44,147.13) node [anchor=north west][inner sep=0.75pt]  [font=\tiny,color={rgb, 255:red, 248; green, 231; blue, 28 }  ,opacity=1 ]  {$t\cot(( \pi -\beta ) /2)$};
% Text Node
\draw (446.02,146.56) node [anchor=north west][inner sep=0.75pt]  [font=\tiny,color={rgb, 255:red, 255; green, 0; blue, 0 }  ,opacity=1 ]  {$t\cot(( \pi -\gamma ) /2)$};

\end{tikzpicture}
    \caption{The length $a(t)$ of one of the sides of the inner parallel set $D(T)_t$.}
    \label{trapezio e triangolo}
    \end{figure}
    Looking at Figure \ref{trapezio e triangolo}, $a(t)$ is given by the difference between the total length $a/2$ and the two coloured sides, which can be calculated as the catheti of a rectangular triangle. Then we find
    \begin{equation*}
        a(t)=\frac{a}{2}-t\left(\cot\left(\frac{\pi-\beta}{2}\right)+\cot\left(\frac{\pi-\gamma}{2}\right) \right)=\frac{a}{2}-t\left(\tan\left(\frac{\beta}{2}\right)+\tan\left(\frac{\gamma}{2}\right) \right).
    \end{equation*}
    Moreover, looking at the triangle T we have that
    \begin{equation*}
        \tan\left(\frac{\beta}{2}\right)=\frac{r(T)}{\frac{P}{2}-b}=\frac{A}{y}, \quad  \tan\left(\frac{\gamma}{2}\right)=\frac{A}{z}.
    \end{equation*}
    Then, using $x+y+z=1$ and \eqref{area}, we find
    \begin{equation*}
        a(t)=\frac{a}{2}\left(1-\frac{2tx}{A}\right).
    \end{equation*}
    In the same way we can compute
    \begin{equation*}
        b(t)=\frac{b}{2}\left(1-\frac{2ty}{A}\right),\quad c(t)=\frac{c}{2}\left(1-\frac{2tz}{A}\right).
    \end{equation*}
    Then, $a(t_0)=0$ if and only if $t_0=A/(2x)$.\\
    Now we want to write the area of the inner parallel set $D(T)_t$. Consider first the case $0\leq t\leq t_0$. If we denote by $T_r^a$ the trapezium with base $a/2$ in Figure \ref{trapezio e triangolo} and with $T_r^b$, $T_r^c$ the trapezia with bases $b/2$, $c/2$ respectively, then
    \begin{equation}\label{Area D(T)_t}
        |D(T)_t|=|D(T)|-2\left(|T_r^a|+|T_r^b|+|T_r^c| \right)=\frac{3}{2}A-2\left(|T_r^a|+|T_r^b|+|T_r^c| \right),
    \end{equation}
    where in the last equality we have used Rogers-Shephard.
    Then, recalling that $T_r^a$ has a longer base of length $a/2$, a shorter base of length $a(t)$ and height $t$, we have
    \begin{equation*}
        |T_r^a|=\frac{(a(t)+a/2)t}{2}=\frac{t}{2}(1-x)\left(1-\frac{tx}{A}\right).
    \end{equation*}
    Analogously
    \begin{equation*}
        |T_r^b|=\frac{(b(t)+b/2)t}{2}=\frac{t}{2}(1-y)\left(1-\frac{ty}{A}\right),\quad |T_r^c|=\frac{(c(t)+c/2)t}{2}=\frac{t}{2}(1-z)\left(1-\frac{tz}{A}\right).
    \end{equation*}
    Then, using $x+y+z=1$, we find
    \begin{equation*}
        2\left(|T_r^a|+|T_r^b|+|T_r^c| \right)=2t\left(1-\frac{tQ}{A}\right),\quad Q=\frac{1-x^2-y^2-z^2}{2}.
    \end{equation*}
    Then from \eqref{Area D(T)_t} we have
    \begin{equation*}
        |D(T)_t|=\frac{3}{2}A-2t+2t^2\frac{Q}{A},\quad 0\leq t\leq t_0.
    \end{equation*}
    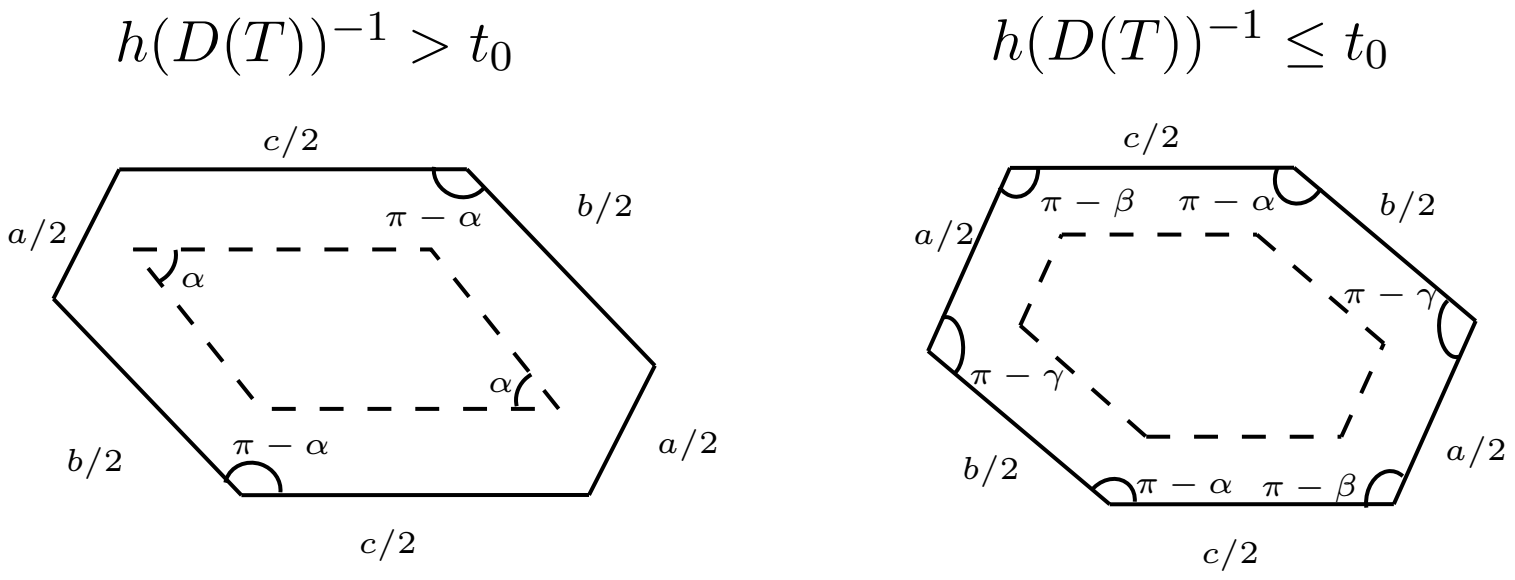
\begin{figure}
    \centering

\tikzset{every picture/.style={line width=0.75pt}} %set default line width to 0.75pt        

\begin{tikzpicture}[x=0.75pt,y=0.75pt,yscale=-1,xscale=1]

%Straight Lines [id:da3326940493969318] 
\draw    (156.22,150.55) -- (243.44,150.5) ;
%Straight Lines [id:da24980092619802863] 
\draw    (109.04,101.27) -- (125.57,68.82) ;
%Straight Lines [id:da6550386100184917] 
\draw    (109.04,101.27) -- (156.22,150.55) ;
%Shape: Boxed Line [id:dp30352381729385347] 
\draw    (212.79,68.78) -- (259.97,118.05) ;
%Straight Lines [id:da787231601902413] 
\draw    (125.57,68.82) -- (212.79,68.78) ;
%Shape: Arc [id:dp2550324689286114] 
\draw  [draw opacity=0] (152.19,147.4) .. controls (152.24,147.15) and (152.31,146.9) .. (152.39,146.65) .. controls (153.53,143.28) and (157.44,141.56) .. (161.11,142.8) .. controls (164.31,143.88) and (166.29,146.85) .. (166,149.83) -- (159.05,148.9) -- cycle ; \draw   (152.19,147.4) .. controls (152.24,147.15) and (152.31,146.9) .. (152.39,146.65) .. controls (153.53,143.28) and (157.44,141.56) .. (161.11,142.8) .. controls (164.31,143.88) and (166.29,146.85) .. (166,149.83) ;  
%Shape: Arc [id:dp6760499513596172] 
\draw  [draw opacity=0] (217.03,73.49) .. controls (215.28,75.59) and (212.14,76.42) .. (209.21,75.34) .. controls (206.05,74.16) and (204.16,71.14) .. (204.53,68.18) -- (211.45,69.3) -- cycle ; \draw   (217.03,73.49) .. controls (215.28,75.59) and (212.14,76.42) .. (209.21,75.34) .. controls (206.05,74.16) and (204.16,71.14) .. (204.53,68.18) ;  
%Shape: Parallelogram [id:dp754436513582921] 
\draw  [dash pattern={on 4.5pt off 4.5pt}] (129.04,88.9) -- (203.8,88.9) -- (235.84,128.9) -- (161.08,128.9) -- cycle ;
%Straight Lines [id:da687050204138927] 
\draw    (243.44,150.5) -- (259.97,118.05) ;
%Straight Lines [id:da565383787219405] 
\draw    (374.1,152.84) -- (445.38,152.8) ;
%Straight Lines [id:da16282516294072802] 
\draw    (328.51,114.39) -- (349.06,68.44) ;
%Shape: Boxed Line [id:dp5588345270595183] 
\draw    (445.38,152.8) -- (465.93,106.85) ;
%Straight Lines [id:da938396218406926] 
\draw    (328.51,114.39) -- (374.1,152.84) ;
%Shape: Boxed Line [id:dp21814552539279763] 
\draw    (420.34,68.39) -- (465.93,106.85) ;
%Straight Lines [id:da3183233311841468] 
\draw    (349.06,68.44) -- (420.34,68.39) ;
%Shape: Arc [id:dp749951616259014] 
\draw  [draw opacity=0] (332.04,106.09) .. controls (333.53,105.39) and (335.22,106.33) .. (336.32,108.73) .. controls (337.79,111.94) and (337.62,116.57) .. (335.94,119.06) .. controls (335.74,119.35) and (335.53,119.6) .. (335.31,119.81) -- (333.27,113.23) -- cycle ; \draw   (332.04,106.09) .. controls (333.53,105.39) and (335.22,106.33) .. (336.32,108.73) .. controls (337.79,111.94) and (337.62,116.57) .. (335.94,119.06) .. controls (335.74,119.35) and (335.53,119.6) .. (335.31,119.81) ;  
%Shape: Arc [id:dp5366337972285791] 
\draw  [draw opacity=0] (356.15,68.23) .. controls (356.15,68.44) and (356.15,68.66) .. (356.14,68.87) .. controls (355.99,73.01) and (353.29,76.04) .. (350.13,75.65) .. controls (348.67,75.47) and (347.36,74.59) .. (346.4,73.3) -- (350.41,68.17) -- cycle ; \draw   (356.15,68.23) .. controls (356.15,68.44) and (356.15,68.66) .. (356.14,68.87) .. controls (355.99,73.01) and (353.29,76.04) .. (350.13,75.65) .. controls (348.67,75.47) and (347.36,74.59) .. (346.4,73.3) ;  
%Shape: Arc [id:dp6638074792113564] 
\draw  [draw opacity=0] (438.48,153.68) .. controls (438.46,153.47) and (438.44,153.25) .. (438.43,153.04) .. controls (438.2,148.92) and (440.58,145.12) .. (443.74,144.57) .. controls (445.19,144.32) and (446.55,144.79) .. (447.63,145.78) -- (444.14,152.04) -- cycle ; \draw   (438.48,153.68) .. controls (438.46,153.47) and (438.44,153.25) .. (438.43,153.04) .. controls (438.2,148.92) and (440.58,145.12) .. (443.74,144.57) .. controls (445.19,144.32) and (446.55,144.79) .. (447.63,145.78) ;  
%Shape: Arc [id:dp5626723161132701] 
\draw  [draw opacity=0] (461.75,115.78) .. controls (460.26,116.3) and (458.63,115.22) .. (457.61,112.79) .. controls (456.22,109.45) and (456.5,104.85) .. (458.24,102.49) .. controls (458.46,102.2) and (458.68,101.96) .. (458.92,101.76) -- (460.76,108.52) -- cycle ; \draw   (461.75,115.78) .. controls (460.26,116.3) and (458.63,115.22) .. (457.61,112.79) .. controls (456.22,109.45) and (456.5,104.85) .. (458.24,102.49) .. controls (458.46,102.2) and (458.68,101.96) .. (458.92,101.76) ;  
%Shape: Arc [id:dp6682638347761042] 
\draw  [draw opacity=0] (427.08,73.51) .. controls (426.97,73.7) and (426.86,73.89) .. (426.74,74.08) .. controls (424.68,77.26) and (420.78,78.34) .. (418.03,76.49) .. controls (415.57,74.84) and (414.86,71.39) .. (416.22,68.41) -- (421.76,70.73) -- cycle ; \draw   (427.08,73.51) .. controls (426.97,73.7) and (426.86,73.89) .. (426.74,74.08) .. controls (424.68,77.26) and (420.78,78.34) .. (418.03,76.49) .. controls (415.57,74.84) and (414.86,71.39) .. (416.22,68.41) ;  
%Shape: Arc [id:dp1264307708026211] 
\draw  [draw opacity=0] (369.68,149.15) .. controls (369.82,148.98) and (369.97,148.83) .. (370.12,148.68) .. controls (372.81,146.01) and (376.78,145.71) .. (378.97,148.02) .. controls (380.03,149.12) and (380.49,150.63) .. (380.38,152.19) -- (374.1,152.84) -- cycle ; \draw   (369.68,149.15) .. controls (369.82,148.98) and (369.97,148.83) .. (370.12,148.68) .. controls (372.81,146.01) and (376.78,145.71) .. (378.97,148.02) .. controls (380.03,149.12) and (380.49,150.63) .. (380.38,152.19) ;  
%Straight Lines [id:da5630568676792923] 
\draw  [dash pattern={on 4.5pt off 4.5pt}]  (383.26,135.88) -- (432.21,135.89) ;
%Straight Lines [id:da8016706436439531] 
\draw  [dash pattern={on 4.5pt off 4.5pt}]  (351.63,107.98) -- (383.26,135.91) ;
%Straight Lines [id:da8937004177817247] 
\draw  [dash pattern={on 4.5pt off 4.5pt}]  (411.03,85.18) -- (442.88,112.48) ;
%Straight Lines [id:da9915461537120437] 
\draw  [dash pattern={on 4.5pt off 4.5pt}]  (362.06,85.16) -- (411.03,85.18) ;
%Straight Lines [id:da6248014631408368] 
\draw  [dash pattern={on 4.5pt off 4.5pt}]  (351.63,107.98) -- (362.06,85.16) ;
%Straight Lines [id:da6354005137541794] 
\draw  [dash pattern={on 4.5pt off 4.5pt}]  (432.21,135.89) -- (442.88,112.48) ;

%Shape: Arc [id:dp8108123182864504] 
\draw  [draw opacity=0] (225.3,128.22) .. controls (224.77,126.02) and (225.42,123.5) .. (227.21,121.64) .. controls (227.74,121.09) and (228.33,120.64) .. (228.96,120.28) -- (231.85,126.1) -- cycle ; \draw   (225.3,128.22) .. controls (224.77,126.02) and (225.42,123.5) .. (227.21,121.64) .. controls (227.74,121.09) and (228.33,120.64) .. (228.96,120.28) ;  
%Shape: Arc [id:dp8130560658499093] 
\draw  [draw opacity=0] (139.67,89.02) .. controls (140.12,91.24) and (139.39,93.73) .. (137.53,95.53) .. controls (136.98,96.06) and (136.37,96.49) .. (135.73,96.82) -- (133.05,90.9) -- cycle ; \draw   (139.67,89.02) .. controls (140.12,91.24) and (139.39,93.73) .. (137.53,95.53) .. controls (136.98,96.06) and (136.37,96.49) .. (135.73,96.82) ;  

% Text Node
\draw (184.22,157.46) node [anchor=north west][inner sep=0.75pt]  [font=\tiny]  {$c/2$};
% Text Node
\draw (110.72,137.06) node [anchor=north west][inner sep=0.75pt]  [font=\tiny]  {$b/2$};
% Text Node
\draw (95.74,79.88) node [anchor=north west][inner sep=0.75pt]  [font=\tiny]  {$a/2$};
% Text Node
\draw (159.89,56.39) node [anchor=north west][inner sep=0.75pt]  [font=\tiny]  {$c/2$};
% Text Node
\draw (238.72,73) node [anchor=north west][inner sep=0.75pt]  [font=\tiny]  {$b/2$};
% Text Node
\draw (259.07,132.55) node [anchor=north west][inner sep=0.75pt]  [font=\tiny]  {$a/2$};
% Text Node
\draw (152.22,133.6) node [anchor=north west][inner sep=0.75pt]  [font=\tiny]  {$\pi -\alpha $};
% Text Node
\draw (190.62,76.4) node [anchor=north west][inner sep=0.75pt]  [font=\tiny]  {$\pi -\alpha $};
% Text Node
\draw (123.02,28) node [anchor=north west][inner sep=0.75pt]    {$h( D( T))^{-1}  >t_{0}$};
% Text Node
\draw (395.62,160.05) node [anchor=north west][inner sep=0.75pt]  [font=\tiny]  {$c/2$};
% Text Node
\draw (335.55,138.98) node [anchor=north west][inner sep=0.75pt]  [font=\tiny]  {$b/2$};
% Text Node
\draw (323.31,79.92) node [anchor=north west][inner sep=0.75pt]  [font=\tiny]  {$a/2$};
% Text Node
\draw (375.73,55.66) node [anchor=north west][inner sep=0.75pt]  [font=\tiny]  {$c/2$};
% Text Node
\draw (440.15,72.82) node [anchor=north west][inner sep=0.75pt]  [font=\tiny]  {$b/2$};
% Text Node
\draw (456.79,134.32) node [anchor=north west][inner sep=0.75pt]  [font=\tiny]  {$a/2$};
% Text Node
\draw (378.96,143.29) node [anchor=north west][inner sep=0.75pt]  [font=\tiny]  {$\pi -\alpha $};
% Text Node
\draw (337.35,115.93) node [anchor=north west][inner sep=0.75pt]  [font=\tiny]  {$\pi -\gamma $};
% Text Node
\draw (354.96,72.3) node [anchor=north west][inner sep=0.75pt]  [font=\tiny]  {$\pi -\beta $};
% Text Node
\draw (410.6,143.7) node [anchor=north west][inner sep=0.75pt]  [font=\tiny]  {$\pi -\beta $};
% Text Node
\draw (431.1,95.84) node [anchor=north west][inner sep=0.75pt]  [font=\tiny]  {$\pi -\gamma $};
% Text Node
\draw (389.63,72.4) node [anchor=north west][inner sep=0.75pt]  [font=\tiny]  {$\pi -\alpha $};
% Text Node
\draw (139.47,93.4) node [anchor=north west][inner sep=0.75pt]  [font=\tiny]  {$\alpha $};
% Text Node
\draw (216.67,119.8) node [anchor=north west][inner sep=0.75pt]  [font=\tiny]  {$\alpha $};
% Text Node
\draw (342.62,27.6) node [anchor=north west][inner sep=0.75pt]    {$h( D( T))^{-1} \leq t_{0}$};

\end{tikzpicture}
    \caption{The inner parallel set $D(T)_{\frac{1}{h(D(T))}}$ corresponding to the Cheeger level of $D(T)$. Where not specified, each angle in the inner parallel set is equal to the corresponding angle in the original set.}
    \label{inner parallel}
    \end{figure}
    Consider now the case $t\geq t_0$. Then $D(T)_t$ is a parallelogram with sides 
    \begin{equation*}
        b(t)=b\left(1-\frac{ct}{A}\right),\quad c(t)=c\left(1-\frac{bt}{A}\right).
    \end{equation*}
    Moreover the interior angles of $D(T)_t$ are $\alpha$ and $\pi-\alpha$ (see Figure \ref{inner parallel}). Looking at T in Figure \ref{T e D(T)}, we have that $\sin(\alpha)=2A/(bc)$, then the height of the parallelogram is given by
    \begin{equation*}
        h(t)=c(t)\sin(\alpha)=\frac{2A}{b}-2t.
    \end{equation*}
    Then
    \begin{equation*}
        |D(T)_t|=b(t)h(t)=2A-2t(1+x)+2t^2\frac{(1-y)(1-z)}{A}, \quad t_0\leq t\leq r({D(T))}.
    \end{equation*}
    What we have found so far is the following
    \begin{equation*}
        |D(T)_t|=\begin{cases}
            \frac{3}{2}A-2t+2t^2\frac{Q}{A},& 0\leq t\leq t_0,\\
            2A-2t(1+x)+2t^2\frac{(1-y)(1-z)}{A},& t_0\leq t\leq r({D(T)}).
        \end{cases}
    \end{equation*}
    Now we want to find $h(D(T))$. To do this, we solve the equation $|D(T)_t|=\pi t^2$. \\
    The first case is $h(D(T))^{-1}\leq t_0$, so when the erosion of $D(T)$ is a hexagon. In this case the equation becomes
    \begin{equation*}
        \frac{3}{2}A-2t+\left(\frac{2Q-A\pi}{A}\right)t^2=0,
    \end{equation*}
    and then
    \begin{equation*}
        t_\pm(D(T))=\frac{1\pm \sqrt{1-3Q+\frac{3}{2}A\pi}}{2Q-A\pi}A.
    \end{equation*}
    Then, since $2Q-A\pi>0$, we have $0<t_-(D(T))<t_+(D(T))$ and the level $t^*(D(T))$ of Theorem \ref{Kawhol-Lachand-Robert} is $t^*(D(T))=t_-(D(T))$. This gives
    \begin{equation*}
        h(D(T))=\frac{1}{A}\frac{2Q-A\pi}{1-\sqrt{1-3Q+\frac{3}{2}A\pi}}.
    \end{equation*}
    Using \eqref{Cheeger T}, a straightforward computation gives
    \begin{equation}\label{rapporto}
        \frac{h(D(T))}{h(T)}=\frac{2}{3}\frac{1+\sqrt{1-3Q+\frac{3}{2}A\pi}}{1+\sqrt{A\pi}}.
    \end{equation}
    Now we recall the following special case of Schur's inequality
    \begin{equation*}
        x^3+y^3+z^3+3xyz\geq xy(x+y)+xz(x+z)+yz(y+z)\quad \forall\, x,\,y,\,z\geq0.
    \end{equation*}
    Rearranging the terms in the previous inequality, we find
    \begin{equation*}
        (x+y+z)^3+9xyz\geq 4(x+y+z)(xy+yz+zx).
    \end{equation*}
    In our case, since $x+y+z=1$, the previous inequality reads as follows
    \begin{equation}\label{Schur}
        Q=\frac{1-x^2-y^2-z^2}{2}=xy+yz+xz
        \leq \frac{1}{4}+\frac{9}{4}xyz=\frac{1}{4}+\frac{9}{4}A^2,
    \end{equation}
    with equality if and only if $x=y=z$. From the isoperimetric inequality for triangles, we have that
    \begin{equation*}
        \max_{P(T)=2}|T|=|T^{eq}|=\frac{1}{3\sqrt{3}},
    \end{equation*}
    with equality if and only if $T=T^{eq}$. Then from \eqref{Schur}
    \begin{equation*}
        Q\leq \frac{1}{4}+\frac{\sqrt{3}}{4}A.
    \end{equation*}
    Combining the previous inequality with \eqref{rapporto}, we get
    \begin{equation*}
        \frac{h(D(T))}{h(T)}\geq \frac{2}{3}\frac{1+\sqrt{\frac{1}{4}+\left(\frac{3}{2}-\frac{3\sqrt{3}}{4\pi}A\pi \right)}}{1+\sqrt{A\pi}}=:f(A\pi).
    \end{equation*}
    It is straightforward to see that $f$ is strictly decreasing on $[0,|T^{eq}\pi|]=[0,\pi/(3\sqrt{3})]$ and then
    \begin{equation*}
        f(A\pi)=\frac{h(D(T^{eq}))}{h(T^{eq})}=f\left(\frac{\pi}{3\sqrt{3}}\right)\iff A\pi=\frac{\pi}{3\sqrt{3}}\iff xyz=\frac{1}{27}.
    \end{equation*}
    Finally the arithmetic-geometric mean inequality gives
    \begin{equation*}
        xyz\leq \left(\frac{x+y+z}{3} \right)^3=\frac{1}{27},
    \end{equation*}
    with equality if and only if $x=y=z=1/3$, that is, if and only if $T$ is equilateral.\\
    The second case is $h(D(T))^{-1}>t_0$, so when the erosion of $D(T)$ is a parallelogram. In this case, the equation $|D(T)_t|=\pi t^2$ becomes
    \begin{equation*}
        2A-2(1+x)t+\left(\frac{2(1-y)(1-z)-\pi A}{A}\right)t^2=0,
    \end{equation*}
    and then
    \begin{equation*}
        \begin{split}
            t_\pm(D(T))&=\frac{1+x\pm\sqrt{(1+x)^2-4(1-y)(1-z)+2\pi A}}{\left(\frac{2(1-y)(1-z)-\pi A}{A} \right)}\\
            &=\frac{1+x\pm\sqrt{(y-z)^2+2\pi A}}{2(1-y)(1-z)-\pi A}A.
        \end{split}
    \end{equation*}
    Since the expression in the denominator in $t_\pm(D(T))$ is positive, we have that \mbox{$0<t_-(D(T))<t_+(D(T))$} and the level $t^*(D(T))$ of Theorem \ref{Kawhol-Lachand-Robert} is $t^*(D(T))=t_-(D(T))$. Then
    \begin{equation*}
        h(D(T))=\frac{1}{t^*(D(T))}=\frac{2(1-y)(1-z)-\pi A}{A(1+x-\sqrt{(y-z)^2+2\pi A})}.
    \end{equation*}
    For brevity, we introduce $w=\sqrt{(y-z)^2+2\pi A}$. Then, using
    \begin{equation*}
        2(1-y)(1-z)=\frac{(1+x)^2-(y-z)^2}{2},
    \end{equation*}
    a straightforward computation gives
    \begin{equation*}
        h(D(T))=\frac{1}{2A}\frac{(1+x)^2-w^2}{1+x-w}.
    \end{equation*}
    Then, from \eqref{Cheeger T}, we have
    \begin{equation*}
        \frac{h(D(T))}{h(T)}=\frac{1+x+w}{2(1+\sqrt{A\pi})}.
    \end{equation*}
    Now we remark that $1+x>w$, since
    \begin{equation*}
        (1+x)^2-w^2=2(2bc-\pi A)=2bc\left(2-\frac{\pi}{2}\sin(\alpha) \right)\geq 2bc\left(2-\frac{\pi}{2}\right)>0.
    \end{equation*}
    The condition $h(D(T))^{-1}>t_0=A/(2x)$ is equivalent to
    \begin{equation*}
        (w-3x+1)(w-x-1)>0,
    \end{equation*}
    and then we find $w<3x-1$.\\
    The next step is to show that in this case $x>1/2$. Assume by contradiction that $1-2x>0$. Then, since $x\geq y\geq z$, we have
    \begin{equation*}
        \pi A=\pi\sqrt{xyz}>\sqrt{2}\pi yz>2yz.
    \end{equation*}
    The latter implies
    \begin{equation*}
        w^2-(3x-1)^2=4x(1-2x)+2(\pi A-2yz)>0,
    \end{equation*}
    which contradicts $w<3x-1$. Moreover, we have that $w=\sqrt{(y-z)^2+2\pi A}\geq \sqrt{2\pi A} $. Then
    \begin{equation*}
        \frac{h(D(T))}{h(T)}=\frac{1+x+w}{2(1+\sqrt{A\pi)}}\geq\frac{1+x+w}{2\left(1+\frac{w}{\sqrt{2}}\right)}=:f(w).
    \end{equation*}
    Using $x>1/2$, a straightforward computation shows that $f'(w)<0$, then $f$ is a decreasing function and, since $w< 3x-1$, $f(w)>f(3x-1)$.
    Finally, the last condition is
    \begin{equation*}
        \frac{h(D(T))}{h(T)}\geq f(w)>f(3x-1)>\frac{2\sqrt{2}}{2\sqrt{2}+1},
    \end{equation*}
    where in the last inequality we have used $x>1/2$. The Theorem follows by observing that
    \begin{equation*}
        \frac{2\sqrt{2}}{2\sqrt{2}+1}\approx 0.738>\frac{h(D(T^{eq}))}{h(T^{eq})}\approx 0.732.
    \end{equation*}
\end{proof}
Finally we prove Theorem \ref{Stabilità}.
\begin{proof}[Proof of Theorem \ref{Stabilità}]
    The inequality \eqref{fkp} for $\lambda_p$ states that
    \begin{equation*}
        \lambda_p(K)\geq\lambda_p(B_r),\quad r=\sqrt{\frac{\abs{K}}{\pi}},
    \end{equation*}
    then
    \begin{equation*}
        \lambda_p(K)\geq\left(\frac{\pi w^2}{4\abs{K}}\right)^\frac{p}{2}\lambda_p(D(K)).
    \end{equation*}
    Then, using the elementary inequality
    \begin{equation*}
        1-(1-s)^\alpha\geq\min\{1,\alpha\}s \quad \text{for } \alpha>0 \text{ and } s\in[0,1],
    \end{equation*}
    we have
    \begin{equation}\label{PrimaDIGromer}
        \begin{split}
            1-\frac{\lambda_p(D(K))}{\lambda_p(K)}&\geq 1-\frac{\abs{K}^\frac{p}{2}}{\abs{D(K)}^\frac{p}{2}}=1-\left(1-\left( 1-\frac{\abs{K}}{\abs{D(K)}}\right)\right)^\frac{p}{2}\\
            &\geq\min\left\{1,\frac{p}{2} \right\}\left(1-\frac{\abs{K}}{\abs{D(K)}}\right).
        \end{split}
    \end{equation}
    Applying Theorem \ref{Groemer} to \eqref{PrimaDIGromer} we find
    \begin{equation*}
        1-\frac{\lambda_p(D(K))}{\lambda_p(K)}\geq \min\left\{1,\frac{p}{2}\right\}\frac{16}{\pi w^2}\inf_{z\in\R^2}d_\mathcal{H}(K,z+D(K))^2.
    \end{equation*}
\end{proof}
\appendix
\section{Appendix}\label{Appendix}
In this appendix, we give an outline of the proof of Theorem \ref{teo monotonia}, namely we prove
\begin{equation}\label{monotonicity}
    \frac{\lambda_p(D(P_N))}{\lambda_p(P_N)}\leq\frac{\lambda_p(D(P_{N+2}))}{\lambda_p(P_{N+2})},\quad\text{for $N$ odd and }p\in\{1,2\}.
\end{equation}
\subsection*{The Cheeger constant}
Let $N\geq3$ be an odd integer. Let $P_N$ be the regular $N$-gon, centered at the origin, with perimeter $P(P_N)=N$ and angles $(N-2)\pi/N$. Then $D(P_N)$ is the regular $2N$-gon centered at the origin with perimeter $P(D(P_N))=N$ and angles $(N-1)\pi/N$. We recall the following formula for the Cheeger constant of a regular polygon (see, for instance, \cite{BucurFragalaPolya})
\begin{equation*}
    h(P_N)=\frac{P(P_N)+\sqrt{P(P_N)^2-4\abs{P_N}\left(N\tan\left(\frac{\pi}{N}\right)-\pi\right)}}{2\abs{P_N}}.
\end{equation*}
Since
\begin{equation*}
    P(P_N)=P(D(P_N))=N,\quad \abs{P_N}=\frac{N}{4\tan\left(\frac{\pi}{N}\right)},\quad \abs{D(P_N)}=\frac{N}{8\tan\left(\frac{\pi}{2N}\right)},
\end{equation*}
we find
\begin{equation*}
    \frac{h(D(P_N))}{h(P_N)}=\frac{\sqrt{2\tan\left(\frac{\pi}{2N}\right)}}{\sqrt{\tan\left(\frac{\pi}{N}\right)}}\frac{N\sqrt{2\tan\left(\frac{\pi}{2N}\right)}+\sqrt{N\pi}}{N\sqrt{\tan\left(\frac{\pi}{N}\right)}+\sqrt{N\pi}}.
\end{equation*}
It is possible to prove that the latter sequence is monotone increasing in $N$. As a consequence we have Theorem \ref{Teo Pol Reg} for $p=1$.
\subsection*{The first eigenvalue of the Laplacian}
In this section we will denote $\lambda(\,\cdot\,)=\lambda_2(\,\cdot\,)$. Let $N\geq3$ be an odd integer and let $P_N^R$ be the regular $N$-gon, centered at the origin with outradius $R>0$ (namely the radius of the smallest ball containing $P_N^R$). We denote by $T(\alpha,R)$ a right open triangle with hypotenuse of length $R$ and one of the acute angle measuring $\alpha$. Let $l_1$ be the cathetus opposite to the angle whose measure is $\alpha$ and let $l_2$, $l_3$ be the hypotenuse and the other cathetus respectively. We define $\mu(T(\alpha,r))$ as the least positive number such that there exists a nontrivial solution to the following problem
\begin{equation*}
    \begin{cases}
        -\Delta v=\mu(T(\alpha,R))v & \text{in }T(\alpha,R)\\
        v=0 & \text{on }l_1\\
        \dfrac{\partial v}{\partial\nu}=0 & \text{on }l_2\cup l_3,
    \end{cases}
\end{equation*}
where $\nu$ is the unit outer normal to $\partial T(\alpha,r)$. It is possible to show that for all $R>0$ and $N\geq3$ (see \cite[Lemma 3]{Nitsch} for the proof), it holds 
\begin{equation*}
    \lambda(P_N^R)=\mu\left(T\left(\frac{\pi}{N},R\right)\right).
\end{equation*}
In the following we choose
\begin{equation*}
    R=R(\alpha)=\frac{\alpha}{\sin \alpha},
\end{equation*}
so that $P(P_N^R)=P(D(P_N^R))=2\pi\cos\alpha$.
Let $\alpha=\pi/2N\in(0,\pi/6]$ and denote $T_\alpha=T(\alpha,R(\alpha))$. Then we can rewrite our functional as follows
\begin{equation*}
    \frac{\lambda(D(P_N^R))}{\lambda(P_N^R)}=\frac{\mu(T_\alpha)}{\mu(T_{2\alpha})},
\end{equation*}
since $D(P_N^R)$ is a regular $2N$-gon with angles given by $(N-1)\pi/N$. Then to prove \eqref{monotonicity} is sufficient to show that
\begin{equation*}
    \frac{d}{d\alpha}\frac{\mu(T_\alpha)}{\mu(T_{2\alpha})}\leq0,
\end{equation*}
that is equivalent to
\begin{equation}\label{aimappendix}
    \mu(T_{2\alpha})\frac{d\mu(T_\alpha)}{d\alpha}-\mu(T_\alpha)\frac{d\mu(T_{2\alpha})}{d\alpha}\leq0.
\end{equation}
We first observe that, calling $m(\alpha,R(\alpha))=\mu(T_\alpha)$, then
\begin{equation}\label{derivata in alpha}
    \frac{d\mu(T_\alpha)}{d\alpha}=\partial_\alpha m(\alpha,R(\alpha))-2m(\alpha,R(\alpha))\left(\frac{1}{\alpha}-\cot \alpha\right),
\end{equation}
where we have used the scaling $m(\alpha,R)=R^{-2}m(\alpha,1)$, the chain rule and the definition of $R(\alpha)$. From \cite[after the proof of Lemma 6]{Nitsch} we have
\begin{equation*}
    \partial_\alpha m(\alpha,R(\alpha))>m(\alpha,R(\alpha))\tan \alpha.
\end{equation*}
Combining the latter with \eqref{derivata in alpha}, we find
\begin{equation}\label{lowerappendix}
    \frac{d\mu(T_\alpha)}{d\alpha}>\mu(T_\alpha)\left(\tan\alpha+2\cot\alpha-\frac{2}{\alpha}\right).
\end{equation}
From \cite[Proof of Lemma 4]{Nitsch} we also have
\begin{equation}\label{partial derivative}
    \partial_\alpha m(\alpha,R(\alpha))=\frac{d}{dt}\left(\mu\left(T\left(\alpha+t,R(\alpha)\frac{\cos(\alpha)}{\cos(\alpha+t)} \right) \right)\bigg|_{t=0} \right)+2\mu\tan \alpha.
\end{equation}
As pointed out in the same proof, the first term appearing on the right hand side of the latter can be seen as the derivative of a Neumann eigenvalue among a family of isosceles triangles in which we are keeping fixed the basis and stretching the triangle. Under this transformation we have from \cite[Lemma 5.1]{LaugesenPanSon} that the eigenvalue does not increase. Then from \eqref{partial derivative} we have
\begin{equation*}
    \partial_\alpha m(\alpha,R(\alpha))\leq2\mu\tan \alpha.
\end{equation*}
Combining the latter with \eqref{derivata in alpha}, we get
\begin{equation}\label{upperappendix}
    \frac{d\mu(T_\alpha)}{d\alpha}\leq 2\mu(T_\alpha)\left(\tan\alpha+\cot\alpha-\frac{1}{\alpha}\right).
\end{equation}
Applying \eqref{lowerappendix}-\eqref{upperappendix} we have
\begin{equation*}
    \mu(T_{2\alpha})\frac{d\mu(T_\alpha)}{d\alpha}-\mu(T_\alpha)\frac{d\mu(T_{2\alpha})}{d\alpha}<2\mu(T_{2\alpha})\mu(T_\alpha)\left(\tan\alpha+\cot\alpha-\tan2\alpha-2\cot2\alpha \right)<0,
\end{equation*}
that is \eqref{aimappendix}.

\paragraph{Funding}
  The authors were partially supported by Gruppo Nazionale per l’Analisi Matematica, la Probabilità e le loro Applicazioni
(GNAMPA) of Istituto Nazionale di Alta Matematica (INdAM).\\
Francesca de Giovanni is partially supported by INdAM GNAMPA 2026 Project ``Optimization problems and geometrical and qualitative aspects of PDE's'', CUP E53C25002010001.\\
Francesco Salerno is partially supported by INdAM GNAMPA 2026 Project ``Processi di diffusione non-lineari: regolarità e classificazione delle soluzioni'', CUP E53C25002010001.
 
\paragraph{Acknowledgments}
The authors would like to thank Ilias Ftouhi for some useful discussions on the Brunn–Minkowski inequality for the Cheeger constant. They are also grateful to Vincenzo Amato, Emanuele Cristoforoni and Alba Lia Masiello for their support during the preparation of this work and for their help in improving the presentation.\\
Francesco Salerno would like to thank Francisco Marín Sola for introducing him to the Rogers–Shephard inequality and for the stimulating discussions on the subject.
\paragraph{AI Usage Declaration}
The authors conceived and developed all the results and proofs in this paper. Claude (Anthropic) was used as an AI assistant for clarification about the Cheeger set of $D(T)$ in the proof of Theorem \ref{Cheeger tra triangoli}, and as an assistant for language editing and typesetting of the manuscript. The authors retain full responsibility for the correctness and content of the final manuscript.

\paragraph{Conflict of interest}
   The authors declare that they have no conflicts of interest with respect to this work.

 \bibliographystyle{plain}
\bibliography{biblio}
\addcontentsline{toc}{chapter}{Bibliography}
\Addresses
\end{document}